\documentclass[11pt,a4paper]{article}
\usepackage{graphicx}
\usepackage{hyperref}
\usepackage[utf8]{inputenc}
\usepackage{amsmath,amsthm,amsfonts}
\usepackage{esint}
\usepackage[backend=biber,style=alphabetic,sorting=nyt,
  maxbibnames=99,giveninits=true,isbn=false,url=false,doi=false]{biblatex}
\newbibmacro{linktitle}[1]{%
  \iffieldundef{doi}
    {\iffieldundef{eprint}
      {\iffieldundef{url}{#1}{\href{\thefield{url}}{#1}}}
      {\href{https://arxiv.org/abs/\thefield{eprint}}{#1}}}
    {\href{https://doi.org/\thefield{doi}}{#1}}}
\DeclareFieldFormat*{title}{\usebibmacro{linktitle}{\mkbibemph{#1}}}
\DeclareFieldFormat{journaltitle}{#1}
\DeclareFieldFormat[article]{volume}{\mkbibbold{#1}}
\DeclareFieldFormat{pages}{#1}
\renewbibmacro{in:}{\ifentrytype{article}{}{\printtext{\bibstring{in}\intitlepunct}}}
\newcommand{\lean}[1]{\texttt{\detokenize{#1}}}
\def\strokedint{\fint}
\def\e{\varepsilon}
\newcommand{\cof}{{\rm cof}}
\newcommand{\Skw}[1]{\ensuremath{\R^{#1\times #1}_\skew}}
\def\skew{\mathrm{skew\,}}
\def\Dnabla{D}
\def\Idd{\mathrm{Id}}
\newcommand{\dd}[1]{\ensuremath{\operatorname{d}\!#1}}
\def\Aff{\mathrm{Aff}}

\def\SO{\mathop{\mathrm{SO}}}
\def\OS{\mathop{\mathrm{O}}}
\def\R{\mathbb{R}}

\def\Z{\mathbb{Z}}
\def\calLn{\calL^n}
\def\diam{\mathrm{diam}}
\def\rank{\mathrm{rank\,}}
\def\calD{\mathcal{D}}
\def\calL{\mathcal{L}}
\def\calP{\mathcal{P}}
\def\calH{\mathcal{H}}

\def\Tr{\mathrm{Tr\,}}
\def\Id{\mathrm{Id\,}}
\def\div{\mathrm{div\,}}
\def\supp{\mathrm{supp\,}}
\def\diag{\mathrm{diag\,}}
\def\dist{\mathrm{dist\,}}
\def\distt{\mathrm{dist}}
\def\Lip{\mathrm{Lip\,}}
\def\curl{\mathrm{curl\,}}
\newcommand*{\loc}{\ensuremath{{\mathrm{loc}} }}
\def\eps{\varepsilon}
\def\N{\mathbb{N}}
\def\vectdue#1#2{\left(\begin{matrix}#1\cr #2\end{matrix}\right)}

\newtheorem{theorem}{Theorem}[section]
\newtheorem{definition}[theorem]{Definition}
\newtheorem{lemma}[theorem]{Lemma}
\newtheorem{remark}[theorem]{Remark}
\numberwithin{equation}{section}
\newcommand\bem{\paragraph{Remark.}}

\newcounter{Nummer}
\newenvironment{steplist}{
\setcounter{Nummer}{0}
\begin{list}{{\em Step \arabic{Nummer}:}}
{\setlength\leftmargin{0pt}
\setlength\labelwidth{0cm}
\setlength\itemindent{.2cm}
\usecounter{Nummer}} 
}{
\end{list}
}
\begin{document}
\begin{center}
\LARGE
Lecture notes on
geometric rigidity\\ and Korn's inequality in elasticity
\\[2mm]
\large Sergio Conti\\
\normalsize Institute for Applied Mathematics, University of Bonn\\[4mm]
December 2, 2026
\end{center}

Geometric rigidity estimates are fundamental tools in the vectorial
calculus of variations, and in particular in problems arising from solid mechanics.
These notes cover two by-now classical results: Korn’s inequality and
the geometric rigidity estimate
for gradient fields
by Friesecke, James and M\"uller.

Korn's inequality states that a gradient field which is close, in an $L^p$ sense,
to the set of skew-symmetric matrices is itself close to a single skew-symmetric matrix. The geometric rigidity estimate is its nonlinear counterpart, with the set of proper rotations in place of the skew-symmetric matrices. Both hold for $1<p<\infty$ but not at the endpoints $p=1$ and $p=\infty$. The counterexample for
$p=1$ can be constructed  using lamination.
The proofs given here emphasize the common structure of the two arguments, and their geometric content.

These notes are accompanied by a Lean formalization of the main results, available under \url{https://github.com/sergioconti/rigidity}.

\tableofcontents

\clearpage

\section{Introduction}
\subsection{Problem setting}
We start with a brief review of the theory of hyperelastic materials.
Let $\Omega\subset\R^n$ denote the reference configuration (a bounded Lipschitz set, not empty). We seek a
deformation $u:\Omega\to\R^n$ which minimizes the free energy
\begin{equation}\label{eqenergy1}
E[u]:=\int_\Omega (W(Du) - b \cdot u) dx
\end{equation}
subject to appropriate boundary conditions. Here, $b:\Omega\to\R^n$ is a given
vector field, representing external forces (such as gravity) and
$W:\R^{n\times n}\to [0,\infty]$ represents the elastic energy density.
A more general formulation is
\begin{equation}\label{eqenergy2}
  E[u]:=\begin{cases}
 \displaystyle \int_\Omega (W(Du) - G(x,u(x))) dx -\int_{\partial\Omega\setminus \Gamma_D} h(x,u(x)) d\calH^{n-1}, &\text{ if }
  u=u_D \text{ on } \Gamma_D,\\
  \infty,&\text{ otherwise.}\end{cases}
\end{equation}
Here $\Gamma_D\subset\partial\Omega$ is the part on the boundary where Dirichlet boundary data are imposed, and $u_D$ is the function that specifies the boundary data, $G$ represents body forces and $h$ boundary forces.

If one rotates a body in space, its internal energy does not change. Therefore
the internal energy does not change if we compose $u$ with a rotation $R\in \SO(n)$, obtaining $\hat u(x):=Ru(x)$. For this reason one assumes
\begin{equation}
  W(RF)=W(F) \text{ for all } F\in\R^{n\times n}, R\in \SO(n)\,.
\end{equation}
We recall that
\begin{equation}
  \SO(n):=\{F\in \R^{n\times n}: F^TF=\Id, \det F=1\}\,.
\end{equation}
A typical example is
\begin{equation}
  W_p(F):=\dist^p(F, \SO(n))
\end{equation}
for some $p\in (1,\infty)$, the usual example is $p=2$. Therefore low-energy deformations have gradients which are pointwise close to the set of rotations, and for the study of nonlinear elasticity it is important to understand properties of such maps.

For smooth maps  a classical result due to Liouville \cite{Liouville1850}
shows that if $\Dnabla u\in \SO(n)$ pointwise, then $\Dnabla u$
is a constant. We give a geometric proof that forms the core of later, quantitative proofs.  A different argument is given in Theorem~\ref{theoliouville2} below.

\begin{theorem}[Liouville]\label{ThLiouville1}
 Let $\Omega\subset\R^n$ be open, $u\in C^1(\Omega;\R^n)$. If $Du\in \SO(n)$ pointwise, then $D^2u=0$ (in particular, $u\in C^\infty$).
\end{theorem}
\begin{proof}
 Let $x_*\in \Omega$. Pick $r>0$ such that $B_r(x_*)\subset\Omega$. For $y,z\in B_r(x_*)$,
 \begin{equation}
  u(y)-u(z)=
  \int_0^1 \frac{d}{dt} u(z+t(y-z))dt=
  \int_0^1 Du(z+t(y-z))(y-z) dt
 \end{equation}
hence
 \begin{equation}\label{eqiso1lip}
  |u(y)-u(z)|\le \int_0^1 |Du(z+t(y-z))(y-z)| dt.
 \end{equation}
 As $Du$ is pointwise an isometry, the integrand equals $|y-z|$, and
 \begin{equation}
  |u(y)-u(z)|\le |y-z|.
 \end{equation}
We next prove the converse inequality. Using the inverse function theorem and $\det Du(x_*)=1$, we obtain an $r'\in(0,r)$ such that $u$ is a bijective map from $B_{r'}(x_*)$ to an open set $\omega\subset\R^n$, with inverse $v\in C^1(\omega;\R^n)$.
Then $Dv(Y)=(Du(v(Y)))^{-1}\in \SO(n)$ for all $Y\in \omega$. Let $\rho>0$ be such that $B_\rho(u(x_*))\subset\omega$. Using the previous argument on $v$ we see that for all $Y$, $Z\in B_\rho(u(x_*))$ we have
 \begin{equation}
  |v(Y)-v(Z)|\le |Y-Z|.
 \end{equation}
Further, $v(B_\rho(u(x_*)))$ is an open set that contains $x_*$, hence there is $\delta\in(0,r)$ such that $B_\delta(x_*)\subset v(B_\rho(u(x_*)))$.
For any $y$, $z\in B_\delta(x_*)$ we have $u(y)$, $u(z)\in B_\rho(u(x_*))$ and therefore
\begin{equation}
|y-z| = |v(u(y))-v(u(z))|\le  |u(y)-u(z)|\le |y-z|.
\end{equation}
Summarizing, we obtained
\begin{equation}\label{equzuyuz}
|y-z|^2 =   |u(y)-u(z)|^2 \hskip3mm\text{ for all $y,z\in B_\delta(x_*)$.}
\end{equation}
Differentiating in $y$ gives
\begin{equation}
 2(y-z)=2(u(y)-u(z)) Du(y)
\end{equation}
and differentiating in $z$
\begin{equation}\label{eq2iddudu}
 -2\Id= -2Du(z)^T Du(y).
\end{equation}
Since $Du(z)\in\SO(n)$ we have $Du(z)Du(z)^T=\Id$. Multiplying \eqref{eq2iddudu} by
$Du(z)$ we obtain 
$Du(z)=Du(y)$, and therefore $u$ is affine in a neighbourhood of $x_*$, which concludes the proof.

The computation starting with \eqref{equzuyuz} can also be done in components. One writes 
\begin{equation}
 \sum_i (y_i-z_i)^2= \sum_i (u_i(y)-u_i(z))^2
\end{equation}
takes the derivative in $y_k$ and obtains
\begin{equation}
 2 (y_k-z_k)= 2 \sum_i (u_i(y)-u_i(z))(\partial_ku_i)(y)
\end{equation}
and then the derivative in $z_j$ gives
\begin{equation}
 - 2\delta_{jk} = -2 \sum_i (\partial_j u_i)(z)(\partial_ku_i)(y)
\end{equation}
which is the same as \eqref{eq2iddudu}.
\end{proof}

Aim of these lectures is to prove a corresponding quantitative estimate, stating that  if $Du$ is close to $\SO(n)$, then $Du$ is close to a constant (using appropriate norms).
We give here self-contained proofs that only use standard background material on Sobolev spaces and (only for $p\ne 2$) the basic estimate from harmonic analysis. Instead of following the original proofs, we try to give a more geometric understanding of the arguments, and to emphasize the common parts of the two proofs. Parts of this were first written for \cite{ChambolleContiFrancfort2016,ContiZwicknagl,ContiGarroni2021Rigidity}.

One key intermediate step is to obtain a similar inequality for the linearization of the set $\SO(n)$. We recall that 
\begin{equation}
T_\Id \SO(n)=\R^{n\times n}_\skew.
\end{equation}
To see this, one considers matrices
$F=\Id+\eps A$. Then
\begin{equation}
F^TF=(\Id+\eps A^T)(\Id+\eps A)=\Id+\eps(A+A^T)+O(\eps^2)
\end{equation}
therefore to leading order in $\eps$ we have
that $F\in \SO(n)$  is the same as $A+A^T=0$.
Variants of this computation will be important below (see~\eqref{eqsonlinear}).

{\em Structure of the notes.}
We discuss Korn's inequality in Section~\ref{secKorn},
the nonlinear Friesecke-James-M\"uller estimate in Section~\ref{secFJM} and counterexamples for the limiting cases $p=1$ and $p=\infty$ in Section~\ref{sec:counterex}.
In Appendix~\ref{app:uniform} we discuss uniform dependence on the shape of the domain.
Along the way we introduce some general tools that are used in the argument:
the $L^p(\R^n)$ singular-integral estimate in Theorem~\ref{theosingintRn}, Whitney's covering Lemma in Lemma~\ref{lemmawhitneycover},
the weighted Poincar\'e inequality in Theorem~\ref{theoweightpoincare}, Piola's identity in Lemma~\ref{lemmadiccov0}, Lipschitz truncation in Theorem~\ref{theo:truncationkp}. While they are certainly of independent interest, they are here presented only when they are needed. Some related results which are not needed but useful for context are also introduced, as for example Liouville's rigidity and variants (Theorems~\ref{ThLiouville1}, \ref{L:grad-in-sym}
and~\ref{theoliouville2}) or Korn's inequality with zero boundary data (Lemma~\ref{lemmakorn1}).
The key results have been formalized, see Section~\ref{secformalization} below. A short summary of the literature is given in Section~\ref{subsecliterature}.

\subsection{Brief history and essential literature}
\label{subsecliterature}
The basic linear inequality (see Theorem~\ref{T:Korn-Version2}), for $p=2$, was first formulated by Korn in 1906--1908 with an involved argument based on potential theory \cite{Korn1906,Korn1908}.
Friedrichs gave a new
direct proof, including domains with corners \cite{Friedrichs1947};
Nitsche constructed an extension operator that preserves bounds on the strain and obtained an elementary proof for Lipschitz sets \cite{Nitsche1981}.
Both questioned Korn's proof in the case without boundary conditions, which is the one considered in these notes (the case of zero boundary values is
     simple, see Lemma~\ref{lemmakorn1}).
A setting in terms of singular integrals and integral representation formulas led to the linear estimate for $p\in (1,\infty)$, see
\cite{Necas1962,Smith1970,HavlacekNecasARMA1970I,Reshetnyak1970a,MosolovMjasnikov1971,Ting72}. A counterexample for $p=\infty$ (Lemma~\ref{lemmaconstrlinftyKorn}) is easy
 \cite{Mityagin1958,DeLeeuwMirkil1964}; the  case $p=1$
 (Theorem~\ref{theostaircasekorn})
 requires a more careful analysis
\cite{Ornstein62,ContiFaracoMaggi2005,KirchheimKristensen2016}. For surveys we refer to \cite{Horgan1995,Ciarlet2010Korn}.

The path towards the nonlinear estimate has been more complex. Already in 1850 Liouville showed that smooth conformal maps in three dimensions are Möbius transformations, which implies that smooth gradient fields with values in $\SO(n)$ are constant, that is, Theorem~\ref{ThLiouville1} for $n=3$ \cite{Liouville1850}.
Reshetnyak extended Liouville's theorem to Sobolev maps
and proved its stability: sequences of gradients which approach $\SO(n)$ in $L^p$ converge to a constant rotation \cite{Reshetnyak67,Reshetnyak1967stability,Reshetnyak94}.
Partial results towards quantitative nonlinear estimates are due to John \cite{JohnCPAM1961,John67} and Kohn \cite{Kohn82}. The key $L^2$ estimate was obtained by
Friesecke, James and Müller in 2002 \cite{FJM02CR,FJM02b}, see Theorem~\ref{satzFJM2002}. Many generalizations followed, including $p\in (1,\infty)$ \cite{ContiSchweizer2006b}, interpolation spaces
\cite{ContiDolzmannMueller2014}, multiwell cases \cite{ChaudhuriMueller2004,DeLellisSzekelyhidi2006,ContiSchweizer2006b,JerrardLorent2013}, maps between manifolds
\cite{KupfermanMaorShachar2019,LuckhausZemas2022rigidity,ContiDolzmannMueller2024},
and gradient maps close to manifolds~\cite{borken2026}.
The counterexamples for $p=1$ and $p=\infty$ follow by linearization from the ones for Korn.

Rigidity estimates have been fundamental for many results in nonlinear elasticity, starting with the derivation of plate, rod and shell theories \cite{FJM02b,MoraMueller2003,FJMM2003,FrieseckeJamesMueller2006,LewickaMoraPakzad2010},
see \cite{Mueller2017Review,Lewicka2023Buch} for recent reviews including a detailed discussion of the literature. Other  important applications have been to
the derivation of linear elasticity from nonlinear elasticity \cite{DalmasoNegriPercivale2002} and the study of phase transitions \cite{ContiSchweizer2006b,ChanConti2015,DavoliFriedrich2020, AkramovKnupferKruzikRuland2024,DavoliFriedrich2025}.

Recent work has focused on materials with defects, essentially in two directions. Models of plasticity and dislocations lead to rigidity and Korn-type estimates for fields which are not gradients, with an error term given by the $\curl$, either as a measure
\cite{GarroniLeoniPonsiglione2010,MuellerScardiaZeppieri2014,LauteriLuckhaus2017,ContiGarroni2021Rigidity}
or in $L^p$
\cite{NeffPaulyWitsch2015,lewintan2021korn,GmeinederSpector2021,GmeinederLewintanNeff2024}.
Models of fracture lead to functionals that control the elastic energy only away from a jump set, and correspondingly to rigidity or Korn-type estimates valid only after an appropriate decomposition of the domain
\cite{ChambolleGiacominiPonsiglione2007,ChambolleContiFrancfort2016,Friedrich2017SBD,Friedrich2018SBD,CagnettiChambolleScardia2022}, see
\cite{chambolle2023existence} for a recent discussion of the literature.

\subsection{Formalization and use of AI}\label{secformalization}

The main results of these notes have been formalized  in the proof assistant Lean~4 \cite{Lean4}, version \texttt{4.36.0}, using the library Mathlib \cite{Mathlib} in the release \texttt{v4.36.0}. The code is available at \cite{LeanCodeRigidity}.
Sobolev spaces are mostly taken from the files in \lean{Sobolev/DeGiorgi/},
adapted from
the
Sobolev part of the project \emph{DeGiorgi} of S.~Armstrong and J.~Kempe  \cite{ArmstrongKempe2026} (Apache~2.0; see \lean{Sobolev/DeGiorgi/NOTICE}).

The formalization follows the strategy  of these notes;
a key ingredient is the
weighted Poincar\'e inequality in Theorem~\ref{theoweightpoincare}.
It includes full proofs of
Whitney's covering (Lemma~\ref{lemmawhitneycover}),
of the truncation result for cubes (Theorem~\ref{theo:truncationkp}), and
of the singular-integral estimate in Theorem~\ref{theosingintRn}. The latter is proved without kernels, via the $L^2$ Helmholtz projection, a Calder\'on--Zygmund decomposition, interpolation and   duality.
The main statements,
Theorems~\ref{T:Korn-Version2}, \ref{theoweightpoincare} and~\ref{satzFJM2002} are formalized in the stronger uniform version of Theorem~\ref{theoextunifLip}.

The formalization skips Theorem~\ref{L:grad-in-sym} and Lemma~\ref{lemmacounterexampleOn}, which are not used
elsewhere, and includes  Lemma~\ref{lemmaconstrlaminate} only for boxes, which suffices for its usage here. The examples of
Lemmas~\ref{lemmaconstrlinfty} and~\ref{lemmaconstrlinftyKorn} are formalized in a smoothed version. All differences
are documented in the repository.

The file \lean{MainResults.lean} states the main theorems in this strongest form, together with the
definitions they use.
The file \lean{Showcase/Statements.lean} contains the key results using only Mathlib, and is written with the aim of
being easy to read. In particular, it contains Korn's inequality and the rigidity estimate for $C^1$ maps on Lipschitz domains, the singular-integral estimate, the weighted Poincar\'e estimate, and the counterexamples for $p=1$.

The code, apart from the files adapted from the DeGiorgi project, was written by the AI models Claude Sonnet~5.5 and Opus~5.5
(Anthropic) under the guidance of the author. The same tools were used for drawing
Figure~\ref{figurestaircase}, for part of the literature search, and
for proofreading, which resulted in several local corrections.
\subsection{About these notes}
These notes grew out of lecture courses given at the University of Bonn in the winter terms
2018/19 and 2024/25, and of minicourses at the Volterra School in Rome (June 2023) and at the
Alphaclass School
``Analytical Methods in
Quantum and Classical Mechanics''
in Turin (June 2025) \cite{ContiSlides2025}. Statements and proofs are to a large
extent taken from the literature discussed in Section~\ref{subsecliterature},
the source of  individual statements
is not always indicated explicitly.

\section{Korn's inequality}\label{secKorn}

Aim of this Section is to prove Korn's inequality (sometimes called Korn's second inequality).  \begin{theorem}[Korn]\label{T:Korn-Version2} 
Let $\Omega \subset \R^n$ be open, bounded, connected,  Lipschitz, $p\in(1,\infty)$.
Then there is  $C=C(p,\Omega)>0$ such that for all $u\in W^{1,p}\bigl(\Omega; \R^n
\bigr)$ one has
\begin{equation}\label{eqKornskw}
\min_{A\in \Skw{n}} \int_\Omega|Du-A|^p\dd{x}\le
C  \int_\Omega |Du+Du^T|^p\dd{x}\,.  
\end{equation}
\end{theorem}

\begin{remark}\label{remarkdiffeerntformulatinosKorn}
It is easy to see that the following two variants are equivalent to \eqref{eqKornskw} (possibly with a different constant):
\begin{equation}\label{eqKornaff}
\min_{a\in \Aff(\R^n;\R^n)} \int_\Omega|u-a|^p+|Du-Da|^p\dd{x}\le
C  \int_\Omega |Du+Du^T|^p\dd{x}
\end{equation}
and
\begin{equation}\label{eqKornrnn}
\min_{A\in \R^{n\times n}} \int_\Omega|Du-A|^p\dd{x}\le
C  \int_\Omega |Du+Du^T|^p\dd{x}.
\end{equation}
\end{remark}
Here and below, $\Aff(\R^n;\R^n)$ denotes the set of affine maps, of the form $a(x)=Ax+b$ for $A\in\R^{n\times n}$, $b\in\R^n$.
\begin{proof}
The implications
\eqref{eqKornaff}$\Rightarrow$\eqref{eqKornrnn}
and \eqref{eqKornskw}$\Rightarrow$\eqref{eqKornrnn} are obvious. The implication 
\eqref{eqKornrnn}$\Rightarrow$\eqref{eqKornaff} follows by Poincar\'e's inequality. It remains to show
\eqref{eqKornrnn}$\Rightarrow$\eqref{eqKornskw}. Assume \eqref{eqKornrnn} holds for some $A$. Then
\begin{equation}
 |\Omega| \, |A+A^T|^p \le C \int_\Omega |Du-A|^p
 + |Du+Du^T|^p dx 
 \le C \int_\Omega |Du+Du^T|^pdx,
\end{equation}
therefore, letting $\hat A:=(A-A^T)/2\in \Skw{n}$, and using 
$|A-\hat A|= |A+A^T|/2$, we obtain
\begin{equation}
\int_\Omega |Du-\hat A|^pdx
\le 2^{p-1} \int_\Omega |Du-A|^pdx + 2^{p-1} |\Omega|\, |\hat A-A|^p
 \le C \int_\Omega |Du+Du^T|^pdx.
\end{equation}
\end{proof}

The general strategy for the proof of Theorem~\ref{T:Korn-Version2}  is as follows:
\begin{enumerate}
 \item Show that without loss of generality $u$ is harmonic;
 \item For regular functions, and in a cube, show an estimate with weaker norms (estimate of $u$ instead of $Du$) but the right scaling;
 \item Use a Whitney covering and harmonicity to pass to a stronger norm (estimates of $D^2u$), with a factor that deteriorates close to the boundary;
 \item Use a weighted Poincar\'e  estimate to bound $Du$ and conclude.
\end{enumerate}

Before starting the proof we present two partial results, which are not used in the proof but illustrate some of the arguments and solve easy special cases.
\begin{theorem}\label{L:grad-in-sym}
 Let $u\in \calD'(\Omega;\R^n)$, $\Omega\subset\R^n$ open, be such that
 $Du+Du^T=0$ as a distribution. Then $D^2u=0$.
\end{theorem}\begin{proof}
We compute
  \begin{equation}\label{eqEudeltau}
    \sum_i \partial_i (\partial_i u_k+\partial_k u_i)=
    \Delta u_k + \partial_k \div u=0
  \end{equation}
  distributionally. Since $2\div u=\Tr (Du+Du^T)=0$ we have $\Delta u_k=0$ for
  all $k$, hence $u$ is harmonic and smooth. 

  At this point one continues as in the proof of Theorem~\ref{ThLiouville1}.
Consider a ball $B_r(x_*)\subset\Omega$. For any $y$, $z\in B_r(x_*)$ and $t\in [0,1]$, let $f(t):=(y-z)\cdot u(z+t(y-z))$. Then
\begin{equation}
  f'(t)=(y-z)\cdot Du(z+t(y-z)) (y-z)
\end{equation}
and since $2v\cdot Duv=v\cdot (Du+Du^T)v=0$ for any vector $v$ we conclude that $f$ is constant. 
Writing $f(1)-f(0)=0$ explicitly leads to
\begin{equation}\label{eqxyfxylinear}
  (y-z)\cdot (u(y)-u(z))=0  \hskip5mm
  \text{ for all } y,z\in B_r(x_*).
\end{equation}
We  differentiate this expression with respect to $y$, obtaining
 \begin{equation}
   u(y)-u(z)+(y-z)Du(y)=0,
 \end{equation}
 and then with respect to $z$, which leads to
 \begin{equation}
   Du(y)+Du^T(z)=0.
 \end{equation}
 This implies $Du(y)=-Du^T(z)$ for all $y,z$ in the ball; this means that $Du$ is constant in this ball. 
 The final step can also be done in components. Consider
\begin{equation}\label{eqxyfxycomp}
\sum_i  (y_i-z_i) (u_i(y)-u_i(z))=0,
\end{equation}
 differentiate in $y_j$ to obtain
\begin{equation}
  u_j(y)-u_j(z)+\sum_i (y_i-z_i) (\partial_j u_i)(y)=0
\end{equation}
  and then in $z_k$ to obtain
\begin{equation}
-(\partial_k u_j)(z)-(\partial_j u_k)(y)=0
\end{equation}
  which is the desired equation.
  \end{proof}

For brevity, in the following we write 
\begin{equation}
Eu:=\frac12(Du+Du^T).
\end{equation}

\begin{lemma}[Korn's first inequality, ``Baby-Korn'']\label{lemmakorn1}
Let  $\Omega \subset \R^n$ be open, $u\in W^{1,2}_0(\Omega; \R^n)$. Then
\begin{equation}
 \int_\Omega |\Dnabla u|^2 \dd{x} \leq 2  \int_\Omega | Eu|^2 \dd{x}\,.
\end{equation}
\end{lemma}
\begin{proof}
If $u\in C^\infty_c(\Omega;\R^n)$ it suffices to integrate by parts twice:
\begin{alignat}1
  \int_\Omega | Eu |^2\,dx=&
  \frac14 \int_\Omega \sum_{i,j=1}^n (\partial_i u_j+ \partial_j u_i)^2\,dx\\
=&
  \frac12 \int_\Omega \sum_{i,j=1}^n (\partial_i u_j)^2 + (\partial_i
  u_j)(\partial_j u_i)\,dx\\
=&  \frac12 \int_\Omega \sum_{i,j=1}^n (\partial_i u_j)^2 + (\partial_j
  u_j)( \partial_i u_i)\,dx\\
=&  \frac12 \int_\Omega |Du|^2 + |\Tr Du|^2\,dx\ge
  \frac12 \int_\Omega |Du|^2 \,dx\,.
\end{alignat}
By density the same holds on $W^{1,2}_0$.
\end{proof}

We now start to present the key ingredients of the proof of Theorem~\ref{T:Korn-Version2}.
The first step is to show that we can reduce to the case that $u$ is harmonic.
\begin{lemma}\label{remarkharmonic}
Under the assumptions of Theorem~\ref{T:Korn-Version2},
\begin{equation}\label{eqKornharm}
\min_{w:\Omega\to\R^n, \text{ $w$ harmonic}} \int_\Omega |Du-Dw|^p\dd{x}\le
C  \int_\Omega |Du+Du^T|^p\dd{x}.
\end{equation}
\end{lemma}
The minimum in~\eqref{eqKornharm} is taken over all
$w\in C^\infty(\Omega;\R^n)$ which are harmonic, in the sense that $\Delta w_i=0$ in $\Omega$ for any $i$.
\begin{proof}
By density we can assume $u\in C^2$ (alternatively, one can understand the next steps in the sense of distributions).
We compute (e.g. writing everything out with indices)
 \begin{equation}
  \div u = \Tr Eu,
 \end{equation}
and\begin{equation}
 \div Eu = \frac12\Delta u + \frac12 D \div u
\end{equation}
so that
\begin{equation}\label{eqDeltauKorn}
 \Delta u = \div f, \hskip1cm f:= 2Eu - \Id \Tr Eu
 \in L^p(\Omega;\R^{n\times n}) .
\end{equation}

We first conclude the proof in the case $p=2$; then show a general argument that applies to any $p\in(1,\infty)$.

  Let $w\in W^{1,2}(\Omega;\R^n)$ be the solution of
  \begin{equation}
    \begin{cases}
      \Delta w=0,& \text{ in }\Omega,\\
      w=u, & \text{ on }\partial\Omega, \text{ as traces}
   \end{cases}
  \end{equation}
  and $z:=u-w$ (the function $w$ is the minimizer of the Dirichlet integral on
  $u+W^{1,2}_0(\Omega;\R^n)$, and smooth inside $\Omega$).  
  The function $z\in W^{1,2}_0(\Omega;\R^n)$ obeys
  \begin{equation}
    \begin{cases}
      \Delta z=\Delta u,& \text{ distributionally in }\Omega, \\
      z=0, & \text{ on }\partial\Omega, \text{ as traces.}
    \end{cases}
  \end{equation}
  From \eqref{eqDeltauKorn}, 
  \begin{equation}
    \Delta z 
    = \div f \hskip5mm \text{ in $\Omega$},
  \end{equation}
so that two partial integrations (which are first performed under higher regularity assumptions, and then extended by density) give
\begin{alignat}1
  \int_\Omega |Dz|^2dx &=
  -\int_\Omega z \Delta z\,dx \\
&=  -\int_\Omega z \div f\,dx
=  \int_\Omega Dz \cdot f\,dx
\le \|Dz\|_{L^2(\Omega)}\|f\|_{L^2(\Omega)}
\end{alignat}
which implies 
\begin{equation}\label{eqkornestdzk}
  \|Dz\|_{L^2(\Omega)}\le \|f\|_{L^2(\Omega)}\le C \|Eu\|_{L^2(\Omega)}
\end{equation}
and concludes the proof if $p=2$.

In the general case, we define $z:\R^n\to\R^n$ by
\begin{equation}
 z := -\div N \ast (f\chi_\Omega)
\end{equation}
where $N$ is the fundamental solution of Laplace's equation in $\R^n$, solving distributionally
$-\Delta N=\delta_0$.
By singular integral estimates (see Theorem~\ref{theosingintRn} below),
\begin{equation}\label{eqsteinkorn}
 \|Dz\|_{L^p(\R^n)} \le C \|f\chi_\Omega\|_{L^p(\R^n)}\le C \|Eu\|_{L^p(\Omega)}.
\end{equation}
Define $w:=u-z\in W^{1,p}(\Omega;\R^n)$. Then $\Delta w=0$ in $\Omega$, and
$\|Dw-Du\|_p=\|Dz\|_p\le C \|Eu\|_p$.
\end{proof}

We recall without proof the singular integral estimate used above
\begin{theorem}\label{theosingintRn}
 Let $p\in (1,\infty)$, let $N$ be the fundamental solution of Laplace's equation in $\R^n$. There is $C=C(n,p)$ such that for any $g\in L^p(\R^n;\R^n)$  with compact support one has $G:=\div (N\ast g)\in W^{1,p}_\loc(\R^n)$ with
\begin{equation}
 \|DG\|_{L^p(\R^n)}\le C \|g\|_{L^p(\R^n)}.
\end{equation}
\end{theorem}
\begin{proof}
 We refer to \cite[Theorem 2 in Section 3.2, Chapter II]{Stein70}.
\end{proof}

The next step is a weaker estimate in a cube. 
\begin{lemma}\label{lemmakornaffine}
  Let $u\in C^{1}( \overline Q_r;\R^n)$, $Q_r:=(0,r)^n$. Then there is an affine map
  $a:\R^n\to\R^n$, $a(x)=Ax+b$,
  such that
  \begin{equation}
  \|u-a\|_{L^\infty(Q_r)} \le C r \|Du+Du^T\|_{L^\infty(Q_r)}\,.
  \end{equation}
\end{lemma}
\begin{proof}
  By scaling it suffices to prove the case $r=1$. Let us check this once in detail with elasticity scaling. We set $U_r(x):=r^{-1} u(rx)$, $U_r:Q_1\to\R^n$. Then the statement with $r=1$ shows that there is $A_r\in \Aff(\R^n;\R^n)$ with
  \begin{equation}
  \|U_r-A_r\|_{L^\infty(Q_1)}
  \le C  \|DU_r+DU_r^T\|_{L^\infty(Q_1)}
  = C  \|Du+Du^T\|_{L^\infty(Q_r)}.
  \end{equation}
Set $a(x):=r A_r(x/r)$. Then
$\|u-a\|_{L^\infty(Q_r)}
=r\|U_r-A_r\|_{L^\infty(Q_1)} $ concludes the proof.

  We   start by showing that for all $x,y\in \overline Q_1$ one has
  \begin{equation}\label{eqxyuxuy}
    |(x-y)\cdot(u(x)-u(y))|\le n\|Du+Du^T\|_{L^\infty}\,.
  \end{equation}
The   proof of (\ref{eqxyuxuy}) is similar to the proof of \eqref{eqxyfxylinear}. We define $f:[0,1]\to\R$ by
\begin{equation}
f(t):=(x-y)\cdot u(y+t(x-y)) 
\end{equation}
and compute
\begin{equation}
f'(t)=(x-y)Du(\dots)(x-y)=(x-y)Eu(\dots)(x-y). 
\end{equation}
A key point is that only the symmetric part of $Du$ enters this expression.
Then $|f(1)-f(0)|\le \|f'\|_\infty$ yields
\begin{equation}\label{eqxyuE}
 |(x-y)\cdot (u(x)-u(y))|\le |x-y|^2 \|Eu\|_{L^\infty}
 \le  |x-y|^2\|Du+Du^T\|_{L^\infty}
\end{equation}
for all $x,y\in \overline Q_1$, so that \eqref{eqxyuxuy} follows.

We 
define
$\delta:=\|Du+Du^T\|_{L^\infty}$,
$A_{ij}:=u_i(e_j)-u_i(0)$, and
show that \eqref{eqxyuxuy} implies $|A+A^T|\le C\delta$.
First,
\begin{equation}
| A_{ii}|=|(u(e_i)-u(0))\cdot (e_i-0)|\le n\delta,
\end{equation}
and then
\begin{equation}\begin{split}
 A_{ij}+A_{ji}=&
(u(e_j)-u(0))\cdot e_i+ (u(e_i)-u(0))\cdot e_j
 \\
 =&
 (u(e_j)-u(e_i))\cdot(e_i-e_j)
 +(u(e_j)-u(0))\cdot e_j
 +(u(e_i)-u(0))\cdot e_i,
 \end{split}
\end{equation}
so that we obtain the desired estimate
\begin{equation}
 |A_{ij}+A_{ji}|\le 3n\delta.
\end{equation}
We define  $a(x):=Ax+u(0)$ and
$w:=u-a$, so that
$|Ew|\le |Eu|+C\delta\le C'\delta$ pointwise. Setting $e_0:=0$, $A_{i0}:=0$,
for all $i=1,\dots, n$, $j=0,\dots, n$ we have
\begin{equation}
w_i(e_j)=u_i(e_j)-a_i(e_j)=
u_i(e_j)-u_i(0)-A_{ij}=0.
\end{equation}
  Let $y\in \overline Q_1$. By \eqref{eqxyuxuy},
  \begin{equation}\label{eqwyei}
    \sum_{i=0}^n |w(y)\cdot (y-e_i)|=
    \sum_{i=0}^n |(w(y)-w(e_i))\cdot (y-e_i)|\le C\delta\,.
  \end{equation}
  It remains to transform these $n+1$ inequalities into an estimate on $|w(y)|$.
  To do this, we show that these equations are sufficiently ``linearly independent''.
  For each $j$, let $T_j$ denote the convex hull of the $n+1$ points  $\{y,e_i\}_{i\ne j}$.
  We show that 
  the union of the $T_j$ contains  
  the convex hull $E$ of the $\{e_i\}$.
  Indeed, if $\alpha\in E\setminus \{y\}$, pick
  $\beta\in \partial E \cap (\alpha+[0,\infty)(\alpha-y))$. Being on the boundary of $E$, $\beta$ is in the convex combination of at most $n$ of the $e_i$; in particular there is $j$ such that
  $\beta\in  T_j$. 
  Since $\alpha$ belongs to the segment joining $\beta$ and $y$, and $y\in T_j$, we obtain $\alpha\in T_j$.
  
  The set $E$ has volume $1/n!$, therefore there is $j$ such that $T_j$ has volume at least $1/(n+1)!$, and
 the $n$ vectors $\{y-e_i\}_{i\ne j}$ form a matrix whose determinant is at least $1/(n+1)$. Hence the corresponding subset of the conditions in \eqref{eqwyei} is uniformly independent, and
  \begin{equation}\label{eqestwpw}
    |w(y)|\le  C\delta\,,
  \end{equation}
  with $C$ depending only on $n$.
\end{proof}

To conclude the proof of Korn's inequality we shall use the following refinement of the usual decomposition of an open set into
countably many cubes.\begin{lemma}[Whitney covering]\label{lemmawhitneycover}
Let $\lambda>1$. Then there is $C=C(n,\lambda)>0$ such that for any open and bounded set
 $\Omega\subset\R^n$ there are
  countably many open cubes   $q_j=x_j+(-r_j, r_j)^n$, 
  $Q_j=x_j+(-\lambda r_j, \lambda r_j)^n$ such that:
  \begin{enumerate}
  \item\label{lemmawhitneycover1} $\Omega= \bigcup_{j\in\N} \overline q_j=\bigcup_{j\in\N} \overline Q_j$;
  \item\label{lemmawhitneycover2} $\sum_j \chi_{Q_j}\le C$, with $C$ depending only on $n$ and $\lambda$;
    \item\label{lemmawhitneycover3} If $x\in Q_j$ then $\frac1{C}r_j\le \dist(x,\partial\Omega)\le C r_j$;
    \item\label{lemmawhitneycover4} For $j\ne k$, $q_j\cap q_k=\emptyset$.
  \end{enumerate}
\end{lemma}
\begin{proof}
We only sketch the arguments, for details see for example
\cite[Th.~3 on page~16]{Stein70}.
  Consider the metric $d_\infty(x,y):=\max_i|x_i-y_i|$ on $\R^n$. 
  Let $\ell_k:=2^{-k}\diam(\Omega)$. We define $V_0:=\Omega$, $A_0:=\emptyset$, and
  iteratively at step $k$ we consider the set of new centers
  \begin{equation}
    A_k := \{ x\in \ell_k \Z^n: 
    x+(0,\ell_k)^n\subset V_{k-1}\text{ and }
    d_\infty(x,\partial\Omega) \ge
    3\lambda \ell_k \} 
  \end{equation}
  and the remainder set
  \begin{equation}
    V_k := V_{k-1}\setminus \bigcup_{x\in A_k}\left( x+[0, \ell_k]^n\right)\,.
  \end{equation}
The cubes $\{q_i\}$ are the cubes $\{x+(0, \ell_k)^n$, $x\in A_k$ for some $k\}$; $Q_i$ is obtained from $q_i$ by scaling.

  By the dyadic structure, for each $x\in \ell_k \Z^n$  and $y\in \ell_h \Z^n$,
  the cubes $x+(0,\ell_k)^n$ and 
  $y+(0,\ell_h)^n$ are either disjoint or one is a subset of the other, so that~\ref{lemmawhitneycover4} holds.
  Therefore any dyadic cube which is contained in $\Omega$ gets taken the first time that the condition
$ d_\infty(x,\partial\Omega) \ge     3\lambda \ell_k $ becomes true. This
implies that
the side length of the cube differs from the distance to the boundary only by
a constant factor, and \ref{lemmawhitneycover3} is proven. Assertion \ref{lemmawhitneycover1} follows similarly. To show \ref{lemmawhitneycover2}
we observe two facts: firstly, at each stage $k$ (i.e., at each fixed length) the
larger cubes have finite overlap; secondly, for any  $y\in \Omega$ by \ref{lemmawhitneycover3} only the
stages with side length comparable to the value
of $\dist(y,\partial\Omega)$ are relevant, and there is a finite number of
those. 
\end{proof}

We shall use the following estimate from 
\cite[Th.~1.5]{Necas1962},
or \cite[Th.~8.8]{Kufner80} (the proof given here  is the same as in \cite[Th.~5.5]{ContiZwicknagl}).

\begin{theorem}[Weighted Poincar\'e]\label{theoweightpoincare}
  Let $\Omega\subset\R^n$ be open, bounded, Lipschitz, connected, $p\in[1,\infty)$. Then there is $C=C(\Omega,p)$ such that for all  $u\in
  W^{1,p}_\loc(\Omega)$ 
\begin{equation}
\min_{b\in\R}  \int_\Omega |u-b|^p(x)dx \le C 
  \int_\Omega |Du|^p(x)\distt^p(x,\partial\Omega)dx\,.
\end{equation}
\end{theorem}
We start with a one-dimensional version.
\begin{lemma}\label{lemmaweightpoint1d}
Let $h>0$, $p\in[1,\infty)$, $\beta\in (0,h)$, 
$f\in W^{1,p}_\loc((-h,\beta))$, $b\in\R$. Then
  \begin{equation}
  \|f-b\|_{L^p((-h,\beta))}^p
  \le 8 \|f-b\|_{L^p((-h,-h/2))}^p  + (4p)^p
  \| (\beta-s)f'(s)\|_{L^p((-h,\beta))}^p.
  \end{equation}
\end{lemma}
\begin{proof}
Let $g:=|f-b|^p\in W^{1,1}_\loc((-h,\beta))$. For any $\alpha\in (-h,-h/2)$ and any $t\in (-h,\beta)$ we have (choosing a continuous representative)
\begin{equation}
 g(t)=g(\alpha) + \int_\alpha^t g'(s) ds.
\end{equation}
We integrate in $t$, 
and simplify the estimate to
\begin{equation}\label{eqbetagg'}
\int_{-h}^\beta g(t)dt\le 2h g(\alpha) + 
\int_{-h}^{-h/2} \int_{-h}^{-h/2} |g'|(s) ds\,dt
+
\int_{-h}^\beta \int_{-h}^t |g'|(s) ds\,dt.
\end{equation}
In the last term we use Fubini to obtain
\begin{equation}
\int_{-h}^\beta \int_{-h}^t |g'|(s) ds\,dt
=
\int_{-h}^\beta \int_{s}^\beta |g'|(s) dt\,ds
=
\int_{-h}^\beta (\beta-s) |g'|(s) ds.
\end{equation}
Since $\beta-s\ge h/2$ for any $s\le -h/2$, 
the same bound holds for the middle term in~\eqref{eqbetagg'}.
We average over $\alpha$ and obtain
\begin{equation}
\int_{-h}^\beta g(t)dt\le 4\int_{-h}^{-h/2} g(s)ds + 2\int_{-h}^\beta (\beta-s) |g'|(s) ds.
\end{equation}
We insert the definition of $g$, computing $|g'|\le p|f-b|^{p-1}|f'|$, so that
\begin{equation}
 \|f-b\|_{L^p((-h,\beta))}^p
 \le 4
 \|f-b\|_{L^p((-h,-h/2))}^p
 + 2p \int_{-h}^\beta (\beta-s) |f'| |f-b|^{p-1} ds.
\end{equation}
By Hölder's inequality the last term can be bounded by
\begin{equation}
 \|f-b\|_{L^p((-h,\beta))}^p
 \le 4
 \|f-b\|_{L^p((-h,-h/2))}^p
 + 2p 
  \|f-b\|_{L^p((-h,\beta))}^{p-1}
 \|(\beta-s)f'(s)\|_{L^p((-h,\beta))}.
\end{equation}
At this point we distinguish two cases, depending on which of the two terms in the right-hand side is larger. If the first one is the larger one, 
then 
\begin{equation}
 \|f-b\|_{L^p((-h,\beta))}^p
 \le 8
 \|f-b\|_{L^p((-h,-h/2))}^p
\end{equation}
and the proof is concluded. Otherwise, 
\begin{equation}
 \|f-b\|_{L^p((-h,\beta))}^p
 \le 4 p 
  \|f-b\|_{L^p((-h,\beta))}^{p-1}
 \|(\beta-s)f'(s)\|_{L^p((-h,\beta))}.
\end{equation}
If $f\in L^p$ it suffices to
divide by the common factor
$  \|f-b\|_{L^p((-h,\beta))}^{p-1}$ and to raise the result to the power $p$ to conclude. If not, one performs the same computation for $\beta'\in (0,\beta)$, and then takes $\beta'\to\beta$ by monotone convergence.
\end{proof}

\begin{proof}[Proof of Theorem \ref{theoweightpoincare}]
Let
\begin{equation}
\eta:=\int_\Omega |Du|^p \distt^p(x,\partial\Omega)\,dx\,.
\end{equation}
For $r>0$, $h>0$, we write
$q_{r,h}:=(-r,r)^{n-1}\times(-h,h)$.

Let us first consider a point $x\in\Omega$. We select an affine isometry
$I_x:\R^n\to\R^n$ such that
$I_x(0)=x$, and then
$r_x>0$, $h_x>0$ such that
$I_x(q_{r_x,h_x})\subset\subset \Omega$. This implies
$\inf\{\dist(y,\partial\Omega): y\in I_x(q_{r_x,h_x})\}>0$ and by the classical Poincar\'e inequality
\begin{equation}\label{eqwpinterior}
 \min_{b\in\R} \|u-b\|_{L^p(I_x(q_{r_x,h_x}))}^p\le C\eta
\end{equation}
(the constant may depend on $x$ via $r_x$, $h_x$, $I_x$, besides of course $p$ and $n$).

Let us now consider a point
$x\in\partial\Omega$. Since $\Omega$ is Lipschitz, there are an affine isometry $I_x$,
$r_x>0$, $h_x>0$,
$\beta_x\in\Lip(\R^{n-1})$,
such that $x=I_x((0,\beta_x(0)))$, $0<\beta_x<h_x$ in $(-2r_x,2r_x)^{n-1}$ and
\begin{equation}
 \Omega\cap I_x(q_{2r_x,2h_x})
 =I_x(\{(y',y_n)\in q_{2r_x,2h_x}:
 y_n<\beta_x(y')\}).
\end{equation}
We first use \eqref{eqwpinterior}
on $I_x((-r_x,r_x)^{n-1}\times (-h_x,-h_x/2))$ and obtain that  there is $b_x\in\R$ with
\begin{equation}
 \|u-b_x\|_{L^p(I_x((-r_x,r_x)^{n-1}\times (-h_x,-h_x/2)))}^p\le C_x\eta.
\end{equation}
Using Lemma
\ref{lemmaweightpoint1d}
for any fixed $y'\in (-r_x,r_x)^{n-1}$ on the function
$t\mapsto u(I_x(y',t))$,
$|t-\beta_x(y')|\le C \dist(I_x(y',t),\partial\Omega)$,
and then Fubini's theorem we conclude that
\begin{equation}\label{eqboundary}
 \|u-b_x\|_{L^p(\Omega\cap  I_x (q_{r_x,h_x}))}^p\le C_x\eta.
\end{equation}

The rest of the proof is like for the usual Poincar\'e inequality:
Since $\overline\Omega$ is compact, it can be covered by finitely many sets of these two types.
Since $\Omega$ is connected, for each pair one can estimate the difference  $|b_x-b_y|^p\le C\eta$. The constants depend only on $\Omega$ (for example via the choice of the points $x$). This concludes the proof.
\end{proof}

\begin{proof}[Proof of Theorem \ref{T:Korn-Version2}]
  \begin{steplist}
    \item {\em Harmonic case.}\\
    We show that if $\Delta w=0$ then
\begin{equation}\label{eqKornaffw}
\min_{A\in\R^{n\times n}} \int_\Omega |Dw-A|^p\dd{x}\le
C  \int_\Omega |Dw+Dw^T|^p\dd{x}.
\end{equation}
Let 
$q_j=x_j+(-r_j/2,r_j/2)^n$
and $Q_j=x_j+(-2r_j,2r_j)^n$ be cubes covering $\Omega$ as in Lemma
\ref{lemmawhitneycover} with $\lambda=4$,
and let $Q_j'=x_j+(-r_j,r_j)^n$ be an intermediate family. For every
 $Q_j'$, by Lemma \ref{lemmakornaffine}
there is an affine function $a_j$ such that 
\begin{equation}
\|w-a_j\|_{L^\infty(Q_j')}
  \le C r_j \|Ew\|_{L^\infty(Q_j')}\,.
  \end{equation}
  Since $w$ is harmonic and $D^2a_j=0$, for all $y\in
q_j$ we have the pointwise estimate
  \begin{equation}
    |D^2w|(y) \le C \frac{1}{r_j^2} \strokedint_{Q_j'} |w-a_j|
    \,dx\le
     C \frac1{r_j} \|Ew\|_{L^\infty(Q_j')}\le
    C \frac{1}{r_j} \strokedint_{Q_j} |Ew|\,dx\,,
  \end{equation}
  which implies
  \begin{equation}
    r_j^p \int_{q_j}|D^2w|^p \,dx\le C  \int_{Q_j} |Ew|^p\,dx\,.
  \end{equation}
We recall that $\dist(x,\partial\Omega)\le C r_j$ for all $x\in q_j$, and that $\sum_j\chi_{Q_j}\le C$.  Summing
over $j$ we obtain 
  \begin{equation}
    \int_\Omega |D^2w|^p \dist^p(x,\partial\Omega) \,dx\le C \int_\Omega |Ew|^p\,dx\,.
  \end{equation}
  By Theorem \ref{theoweightpoincare} 
  there is $A\in \R^{n\times n}$ such that
  \begin{equation}
    \int_\Omega |Dw-A|^p\,dx\le C \int_\Omega |Ew|^p\,dx\,.
  \end{equation}
which is 
\eqref{eqKornaffw}.

\item {
    \em Reduction to harmonic case.}\\
Let $u$ be as in the statement. By Lemma~\ref{remarkharmonic}
there is a harmonic function $w$ with 
\begin{equation}\label{eqKornharm2}
\int_\Omega |Du-Dw|^p\dd{x}\le
C  \int_\Omega |Eu|^p\dd{x}.
\end{equation}
Using Step 1, $|Ew|\le |Eu|+|Dw-Du|$ and~\eqref{eqKornharm2} there is $A\in\R^{n\times n}$ with 
\begin{equation}
    \int_\Omega |Dw-A|^p\,dx\le C \int_\Omega |Eu|^p\,dx. 
\end{equation}
With another triangular inequality and application of~\eqref{eqKornharm2} we obtain~\eqref{eqKornrnn}, and then 
the proof is concluded by Remark~\ref{remarkdiffeerntformulatinosKorn}.
  \end{steplist}
  \end{proof}

\section{Geometric rigidity}\label{secFJM}

Aim is to prove
the following result by
Friesecke, James and Müller \cite{FJM02b}.
\begin{theorem}[Friesecke, James and Müller 2002]\label{satzFJM2002}
Let $\Omega \subset \R^n$ be an
open, bounded, connected, Lipschitz set, let
$p\in (1, \infty)$. Then there is
a constant  $C>0$  such that for all $u\in W^{1,p}\bigl(\Omega; \R^n
\bigr)$ one has
\begin{equation}
\min_{A\in \SO(n)} \int_\Omega|Du-A|^p\dd{x}\le
C  \int_\Omega\dist^p(Du,\SO(n)) \dd{x}\,.  
\end{equation}
\end{theorem}
The original paper gives the $p=2$ estimate, the $p\in(1,\infty)$ case is similar, see \cite[Prop.~2.6]{ContiSchweizer2006b} or \cite{ContiDolzmannMueller2014}.

As in Remark~\ref{remarkdiffeerntformulatinosKorn}, in the left-hand side one can equivalently minimize over $\R^{n\times n}$ or consider the $W^{1,p}$-distance from affine functions.

The structure of the proof is similar to the one of
Theorem~\ref{T:Korn-Version2}.
We start by reducing to the case of a cube. This is a very general fact, that we already used in Step 1 of the proof of the linear estimate and can be applied for a wider class of estimates, as for example in \cite{ContiGarroni2021Rigidity,ContiZwicknagl}. We state it here in general terms, using $g$ to represent $Du$ here, to emphasize that we do not use that it is a gradient field. For this section only the case $k=n^2$, $g=Du$ is relevant.
\begin{lemma}\label{lemmamollify}
Let $\Omega\subset\R^n$ be a bounded, connected Lipschitz set,
$p\in[1,\infty)$, $\lambda>1$ and $C_*>0$, $k\in\N$.
Then there is $C=C(\Omega,p,k, \lambda, C_*)$ such that the following holds.

Let $g\in L^{p}(\Omega;\R^k)$, $f\in L^p(\Omega)$,
be such that for any pair of cubes $q=x+(-r,r)^n$, $Q=x+(-\lambda r,\lambda r)^n\subset\Omega$ one has
 \begin{equation}\label{eqminAqQ}
\min_{A\in \R^{k}} \|g-A\|_{L^p(q)}\le
C_*  \|f\|_{L^p(Q)}\,.  
\end{equation}
Then
\begin{equation}
\min_{A\in \R^{k}} \|g-A\|_{L^p(\Omega)}\le
C  \|f\|_{L^p(\Omega)}\,.  
\end{equation}
\end{lemma}
\bem This means that if we can find $\lambda>1$ and $C_*>0$ such that for each pair of cubes
$q$, $Q$ as above the estimate
\begin{equation}
\min_{A\in \R^{n\times n}} \|Du-A\|_{L^p(q)}\le
C_*  \|\dist(Du,\SO(n))\|_{L^p(Q)}
\end{equation}
holds, 
then Theorem~\ref{satzFJM2002} holds.
\begin{proof}
 Let $q_i:=x_i+(-r_i/2,r_i/2)^n
 \subset\subset Q_i=x_i+(-\lambda r_i,\lambda r_i)^n$ give a Whitney cover of $\Omega$, as obtained in Lemma~\ref{lemmawhitneycover} with $2\lambda$ in place of $\lambda$. 
 Let $q_i':=x_i+(-r_i,r_i)^n$, and let
 $\theta_i\in C^1_c(q_i')$ be a partition of unity
 subordinated to this cover of $\Omega$, i.e., $\sum_i\theta_i=1$ in $\Omega$ and $\|D\theta_i\|_{L^\infty}\le C/r_i$.
By the assumption~\eqref{eqminAqQ} used on the cubes $q'_i$ and $Q_i$, for each $i$ there is $A_i\in \R^{k}$ such that
 \begin{equation}\label{eqDuAif}
  \| g-A_i\|_{L^p(q_i')} \le C_*
  \| f\|_{L^p(Q_i)} .
 \end{equation}
We define $G:=\sum_i A_i \theta_i\in C^1(\Omega;\R^{k})$ and compute (using that $\sum_i D\theta_i=D1=0$, and that in a neighbourhood of each point only finitely many summands are nonzero to ensure convergence)
\begin{equation}
 DG=\sum_i A_iD\theta_i = \sum_i (A_i-g)D\theta_i.
\end{equation}
Using the properties of the Whitney cover we obtain
\begin{equation}\begin{split}
 \|\dist(x,\partial\Omega) DG\|_{L^p(\Omega)}^p
 &\le C \sum_i
 (r_i \|D\theta_i\|_\infty )^p\|A_i-g\|_{L^p(q_i')}^p \\
 &\le 
 C \sum_i
 \|f\|_{L^p(Q_i)}^p \\
 &\le 
 C \int_\Omega \sum_i\chi_{Q_i} |f|^p dx 
 \le C \|f\|_{L^p(\Omega)}^p,
\end{split}\end{equation}
and with the weighted Poincar\'e estimate we
obtain that there is $A_*\in\R^{k}$ with
\begin{equation}
 \|G-A_*\|_{L^p(\Omega)}^p \le C \|f\|_{L^p(\Omega)}^p.
\end{equation}
At the same time, by definition of $G$
and \eqref{eqDuAif},
\begin{equation}
 \|G-g\|_{L^p(\Omega)}^p =
 \|\sum_i \theta_i (A_i-g)\|_{L^p(\Omega)}^p \le C
 \sum_i \|A_i-g\|_{L^p(q_i')}^p
 \le
 C \|f\|_{L^p(\Omega)}^p.
\end{equation}
A triangular inequality concludes the proof.
\end{proof}

We next discuss how to separate the harmonic part.
We first recall that, since the determinant is a null Lagrangian, every smooth function obeys its Euler-Lagrange equation. If $u$ is a smooth diffeomorphism, this can be derived applying the change-of-variables formula and differentiating. Formally, if one fixes
a diffeomorphism $u\in C^2(\Omega;\R^n)$ then for any
$\varphi\in C^2_c(\Omega;\R^n)$ one has
\begin{equation} 
0= \frac{d}{dt}|_{t=0}
 \int_\Omega 
 \det (Du+tD\varphi) dx
 =\int_\Omega \cof Du:D\varphi dx
 =-\int_\Omega \varphi\div\cof Dudx,
\end{equation}
hence $\div\cof Du=0$.
However, making this rigorous is not immediate.
Since it is basically an algebraic fact, we give a direct proof.
\begin{lemma}[Piola identity]\label{lemmadiccov0}
Let $\cof:=D\det$, $\cof: \R^{n\times n}\to\R^{n\times n}$. Then for any $\Omega\subset\R^n$ open and any $u\in
W^{1,n-1}_\loc(\Omega;\R^n)$ one has
$\div\cof Du=0$ (distributionally).
\end{lemma}
\begin{proof}
  We write
  \begin{equation}
    \det \xi = \sum_{\sigma\in S_n} (-)^\sigma \prod_{i=1}^n \xi_{i,\sigma(i)}
  \end{equation}
(the sum is over permutations, and $(-)^\sigma$ is the parity)  and compute
  \begin{equation}
    (\cof \xi)_{ab}
    =\frac{\partial }{\partial\xi_{ab}}\det\xi
    =\sum_{\sigma(a)=b} (-)^\sigma \prod_{i\ne a}
    \xi_{i,\sigma(i)}.
  \end{equation}
Assume now that $u\in C^2(\Omega;\R^n)$. Then
  \begin{alignat}1
    D_j (\cof Du)_{aj}=&\sum_{\sigma(a)=j} (-)^\sigma D_j\prod_{i\ne
      a}D_{\sigma(i)} u_i\\
=&\sum_{\sigma(a)=j} (-)^\sigma \sum_{i\ne a} D_jD_{\sigma(i)} u_i
\prod_{k\ne  i, a} D_{\sigma(k)} u_k\,.
  \end{alignat}
  To take the divergence we sum over $j$. Then all permutations are again
  possible, and $j=\sigma(a)$.
  \begin{alignat}1
    \sum_j D_j (\cof Du)_{aj}=&\sum_{\sigma} (-)^\sigma \sum_{i\ne a}
    D_{\sigma(a)}D_{\sigma(i)} u_i
\prod_{k\ne  i, a} D_{\sigma(k)} u_k\,.
  \end{alignat}
  Swapping $\sigma(i)$ and $\sigma(a)$  changes the sign of the permutation,
  but not the summand. Therefore the sum is zero.

This proves that $\div\cof Du=0$ for all smooth $u$. The statement follows by
density.
\end{proof}

We next recall the following basic property of $\cof$ (which is often used as way to explicitly compute the inverse of a matrix / the solution of a linear system).
\begin{lemma}
 For any $F\in\R^{n\times n}$, it holds $F^T\cof F = \det F\Id$. In particular, if $R\in \SO(n)$ then $\cof R=R$.
\end{lemma}
Notation: for $a\in\R^m$, $b\in\R^n$, $a\otimes b\in\R^{m\times n}$ is the matrix with entries $(a\otimes b)_{ij}=a_ib_j$.
\begin{proof}
Consider $f:\R\to\R$, $f(t):=\det(F (\Id +t e_i\otimes e_j))$. Then
$f(t)=
\det F\det (\Id +t e_i\otimes e_j)=
(1+t\delta_{ij}) \det F$,
so that $f'(t)= \delta_{ij}\det F$. At the same time,
by the chain rule
\begin{equation}
 f'(t)=\cof(F (\Id +t e_i\otimes e_j)):(Fe_i\otimes e_j),
\end{equation}
so that $f'(0)=\cof F:(Fe_i\otimes e_j)=e_i\cdot (F^T\cof F)e_j$, and we obtain
\begin{equation}
 F^T \cof F=\det F \Id.
\end{equation}
\end{proof}

We can use the last two lemmas to prove a version of Liouville's theorem without assuming continuity of the gradient.
\begin{theorem}[Liouville 2]\label{theoliouville2}
 Let $\Omega\subset\R^n$ be open, $u\in W^{1,\infty}(\Omega;\R^n)$. If $Du\in \SO(n)$ pointwise almost everywhere, then $D^2u=0$.
\end{theorem}
\begin{proof}
Since the matrices in
$\SO(n)$ coincide with their
cofactor one has  $Du=\cof Du$ almost everywhere, and the Piola identity implies
\begin{equation}
0=\div\cof \Dnabla u=\div\Dnabla u=\Delta u
\end{equation}
distributionally.
Therefore $u$ is smooth, and the assertion follows from Theorem~\ref{ThLiouville1}.

We next give an alternative proof that does not use
Theorem~\ref{ThLiouville1}. This is based on the identity
\begin{equation}\label{eqrigiditylapl}
2|\Dnabla^2u|^2=\Delta |\Dnabla u|^2 - 2 \Dnabla u\cdot \Dnabla  \Delta u
\end{equation}
(for this computation it is important to use the Frobenius norm for matrices).
To prove \eqref{eqrigiditylapl},
one computes with  implicit sum over repeated indices
\begin{equation}\begin{split}
\Delta |Du|^2=& \partial_i\partial_i (\partial_j u_k\partial_j u_k)
= 2  \partial_i(\partial_i \partial_j u_k\partial_j u_k)\\
=& 2  \partial_i\partial_i \partial_j u_k\partial_j u_k+
2  \partial_i \partial_j u_k\partial_i\partial_j u_k
=2D\Delta u\cdot Du + 2 |D^2u|^2.
                \end{split}
\end{equation}
Therefore \eqref{eqrigiditylapl} holds.
Since $\Delta u=0$ and $|\Dnabla u|^2=n$ is constant, \eqref{eqrigiditylapl} immediately implies  $\Dnabla^2u=0$.
\end{proof}

This allows us to obtain a rigidity estimate for harmonic functions.
\begin{lemma}\label{propFJMinteriorharm}
Let $Q=(-2,2)^n$,  $q=(-1/2,1/2)^n$. There
is a constant $C=C(n,p)$ 
such that for any harmonic function $w\in C^\infty\cap W^{1,p}(Q;\R^n)$ one has
\begin{equation}
\min_{A\in\R^{n\times n}}  \|\Dnabla w-A\|_{L^p(q)} \le C
\|\dist(\Dnabla w,\SO(n))\|_{L^p(Q)}\,.
\end{equation}
\end{lemma}
\begin{proof}We define
\begin{equation}
\e:=\|\dist(\Dnabla w, \SO(n))\|_{L^p(Q)}.
\end{equation}
The harmonic function $w$  by (\ref{eqrigiditylapl}) 
satisfies
\begin{equation}
\frac12\Delta(|\Dnabla w|^2-n) = \Dnabla w\cdot \Delta\Dnabla w +
|\Dnabla^2 w|^2=|\Dnabla^2 w|^2\,.
\end{equation}
Testing with a smooth  cutoff function $\eta\in
C^\infty_0(Q;[0,1])$ such that $\eta=1$ in $Q'':=(-1,1)^n$, we get
\begin{equation}
\label{eqd2wta}
\begin{split}
\int_Q |\Dnabla^2 w|^2\eta\,dx &=
\frac12\int_Q \eta \Delta( |\Dnabla w|^2-n)\,dx \\
 &\le \sup_Q|\Delta \eta|
\int_{\supp\eta} \left| |\Dnabla w|^2-n\right| dx.
\end{split}
\end{equation}
The function $f(F):=|F|^2-n$ 
vanishes on $\SO(n)$, is smooth, and its derivative has linear growth,  therefore 
\begin{equation}
 |f(F)|\le C (|F|+1) \dist(F,\SO(n)). 
\end{equation}
At the same time, since $Dw$ is harmonic we have
\begin{equation}
 \max_{\supp\eta} |Dw|
 \le C \|Dw\|_{L^p(Q)}
 \le C (1 + \|\dist(Dw,\SO(n))\|_{L^p(Q)}).
\end{equation}
Inserting these two estimates,
\begin{equation}
\int_{\supp\eta} ||Dw|^2-n| dx
 \le 
 C (1 + \|\dist(Dw,\SO(n))\|_{L^p(Q)}) \|\dist(Dw,\SO(n))\|_{L^p(Q)}
\end{equation}
therefore
\eqref{eqd2wta} becomes
\begin{equation}
\int_{Q''} |\Dnabla^2 w|^2\,dx  \le C\eps+C\eps^2 .
\end{equation}
Since $w$ is harmonic, so is $\Dnabla^2 w$, and  therefore in the smaller cube
$Q':=(-3/4,3/4)^n$ one has
\begin{equation}\label{eqnabla2wlinfty}
\left\|\Dnabla^2 w\right\|_{L^\infty(Q')} \le 
C\left\|\Dnabla^2 w\right\|_{L^2(Q'')} \le 
C\eps^{1/2}+C\eps
\end{equation}
and there
 is a matrix $A\in \R^{n\times n}$ such that
\begin{equation}\label{eqchoiceF}
\| \Dnabla w-A\|_{L^\infty(Q')} \le C \e^{1/2}+C\eps\,.
\end{equation}
If $\eps\ge 1$, we are done. If instead $\eps<1$, we linearize. First we observe that
\begin{equation}\label{eqfrotationfj}
  \dist(A,\SO(n))\le \strokedint_{Q'} |\Dnabla w-A| + \dist(\Dnabla w, \SO(n))\, dx
  \le C \e^{1/2}
\end{equation} 
hence in~\eqref{eqchoiceF} we can choose the
matrix $A$ to be a rotation. Replacing $w$ by $A^Tw$ we can reduce to the case
$A=\Id$. Therefore in the following we can assume
\begin{equation}\label{eqnablawlinfty}
\| \Dnabla w-\Id\|_{L^\infty(Q')} \le C \e^{1/2}\,.
\end{equation}

The final step is based on an application of Korn's inequality to the
linearization around the identity. The key property is that the
distance from $\SO(n)$ controls the distance from the antisymmetric
matrices up to a higher-order correction, in the sense that
for any matrix $F$
\begin{equation}\label{eqsonlinear}
\left| \frac{F+F^T}{2}-\Idd\right|\le \dist(F,\SO(n)) + 2 |F-\Idd|^2\,.
\end{equation}
To see this, pick $R\in \SO(n)$ with $|F-R|=\dist(F,\SO(n))$, and observe that
\begin{equation}
 |R-\Id|\le |R-F|+|F-\Id| = \dist(F,\SO(n))+|F-\Id|\le 2 |F-\Id|.
\end{equation}
Therefore, expanding and using $R^TR=\Id$,
\begin{equation}
 |R+R^T-2\Id |=|(R-\Id)^T(R-\Id)|\le 4|F-\Id|^2
\end{equation}
and
\begin{equation}
\left| \frac{F+F^T}{2}-\Idd\right|\le 
|F-R|+\left| \frac{R+R^T}{2}-\Idd\right|\le 
\dist(F,\SO(n)) + 2|F-\Idd|^2\,,
\end{equation}
which proves (\ref{eqsonlinear}).

Korn's inequality applied to $v(x):=w(x)-x$ shows  there is $G\in \R^{n\times n}$ such that 
\begin{eqnarray*}
\|\Dnabla w-\Id-G\|_{L^p(Q')} &\le& C 
\left\|\frac{\Dnabla w+\Dnabla w^T}{2}-\Idd\right\|_{L^p(Q')} \\
&\le& C \left\|\dist(\Dnabla w,\SO(n))\right\|_{L^p(Q')} 
+C \| \Dnabla w-\Idd\|^2_{L^{2p}(Q')}
\end{eqnarray*}
(we are using a weaker statement here, only on a cube and for harmonic functions, and a weaker norm would suffice).

The last term is controlled by (\ref{eqnablawlinfty}) and
therefore 
\begin{equation}\label{eqnablawidg}
  \|\Dnabla w-\Id-G\|_{L^p(Q')} \le C \e\,,
\end{equation}
which concludes the proof.
\end{proof}

It remains to prove the following:
\begin{lemma}\label{propFJMinterior}
Let $r>0$, $Q:=(-2r,2r)^n$,  $q:=(-r/2,r/2)^n$. There
is a constant $C=C(n,p)$ 
such that for any $u\in W^{1,p}(Q;\R^n)$ one has
\begin{equation}\label{eqnabla2wharm}
\min_{A\in\R^{n\times n}}  \int_q |\Dnabla u-A|^p \, dx\le C
\int_Q \dist^p(\Dnabla u,\SO(n))\, dx\,.
\end{equation}
\end{lemma}
\begin{proof}
By scaling we can assume $r=1$
(this means that we can apply the result for $r=1$ to the function $U:(-2,2)^n\to\R^n$ defined by $U(x):=r^{-1}u(rx)$, which obeys
$DU(x)=Du(rx)$).
We first assume that $\|Du\|_{L^\infty}\le M$, and prove the result with an $M$-dependent constant.
 
We separate the harmonic part as was done in Lemma~\ref{remarkharmonic}.
By the Piola identity (Lemma~\ref{lemmadiccov0}),
\begin{equation}
\Delta u =\div Du = \div (Du-\cof Du)=\div f,
\end{equation}
where
\begin{equation}
 f:= Du-\cof Du\in L^\infty(Q;\R^{n\times n}).
\end{equation}
The function $F\mapsto F-\cof F$ is smooth and vanishes on $\SO(n)$, therefore
$|F-\cof F|\le C(n,M)\dist(F,\SO(n))$ for all
 matrices $|F|\le M$,
 and
 \begin{equation}
  \|f\|_{L^p(Q)}\le C(n,M)\|\dist(Du,\SO(n))\|_{L^p(Q)}.
 \end{equation}

If $p=2$, let $w\in W^{1,2}(Q;\R^n)$ be the solution of
  \begin{equation}
    \begin{cases}
      \Delta w=0,& \text{ in }Q,\\
      w=u, & \text{ on }\partial Q, \text{ as traces}
   \end{cases}
  \end{equation}
  and $z:=u-w\in W^{1,2}_0(Q;\R^n)$, so that
  \begin{equation}
    \begin{cases}
      \Delta z=\Delta u=\div f,& \text{ distributionally in }Q, \\
      z=0, & \text{ on }\partial Q, \text{ as traces.}
    \end{cases}
  \end{equation}
  As in
Lemma~\ref{remarkharmonic} two partial integrations lead to
\begin{equation}
  \|Dz\|_{L^2(Q)}\le \|f\|_{L^2(Q)}\le C \|\dist(Du,\SO(n))\|_{L^2(Q)}.
\end{equation}

In the general case,
again as in Lemma~\ref{remarkharmonic},
we define $z:\R^n\to\R^n$ by
\begin{equation}
 z := -\div N \ast (f\chi_Q)
\end{equation}
and obtain with Theorem~\ref{theosingintRn}
\begin{equation}
 \|Dz\|_{L^p(\R^n)} \le C \|f\|_{L^p(\R^n)}\le C \|\dist(Du,\SO(n))\|_{L^p(Q)}.
\end{equation}
Define $w:=u-z\in W^{1,p}(Q;\R^n)$. Then $\Delta w=0$ in $Q$, and
$\|Dw-Du\|_p=\|Dz\|_p$.

In both cases, we obtained $u=w+z$, $\Delta w=0$, and
\begin{equation}\label{eqestimatenablazlp}
\left\|\Dnabla z\right\|_{L^p} \le C\|\dist(\Dnabla u,
\SO(n))\|_{L^p}
\end{equation}
so that
\begin{equation}\label{eqestimatenablazlpb}
\|\dist(\Dnabla w,
\SO(n))\|_{L^p}
\le \|\dist(\Dnabla u,
\SO(n))\|_{L^p}
+
\left\|\Dnabla z\right\|_{L^p} \le C\|\dist(\Dnabla u,
\SO(n))\|_{L^p},
\end{equation}
and the assertion with $C=C(n,p,M)$ follows from Lemma~\ref{propFJMinteriorharm}.

It only remains to truncate.
Let $v\in W^{1,\infty}(Q;\R^n)$ be a Lipschitz truncation of $u$, obtained via Theorem \ref{theo:truncationkp} below with $\lambda=2\sqrt n$.
The reason for this choice is that
$|R|=\sqrt n$ for all $R\in \SO(n)$, so that
   \begin{equation}
    |F|\le \min_{R\in\SO(n)}
    |R|+|R-F|=\sqrt n + \dist(F,\SO(n))
   \end{equation}
and
   \begin{equation}
    |F|\le 2\dist(F,\SO(n))
    \text{ for all $F$ with $|F|\ge\lambda$.}
   \end{equation}
Therefore
  \begin{equation}
    \int_{\{|Du|\ge \lambda\}} |Du|^p \, dx\le
2^p    \int_Q \dist^p(Du,\SO(n))\, dx\,.
  \end{equation}
  In particular, 
  \begin{equation}
    \|Du-Dv\|_p \le C \|\dist(Du,\SO(n))\|_p
  \end{equation}
and
  \begin{equation}
    \|\dist(Dv,\SO(n))\|_p \le C \|\dist(Du,\SO(n))\|_p\,.
  \end{equation}
Therefore it suffices to prove the assertion for $v$. The rest has been already proven.
\end{proof}

\begin{proof}[Proof of Theorem \ref{satzFJM2002}]
It follows from Lemma~\ref{propFJMinterior} and Lemma~\ref{lemmamollify}.
The matrix is replaced by a rotation as in Remark~\ref{remarkdiffeerntformulatinosKorn}.
\end{proof}

In the final part we used the following truncation result, which is a minor variant of the one given in
Sect. 6.6.2 of \cite{EvansGariepy}, see Prop. A.1 of \cite{FJM02b}.
The result is older, see  \cite{liu1977luzin,AcerbiFusco1988approximation}.
We only need it for the case that $\Omega$ is a cube, which is easier to prove than the statement for general Lipschitz sets.
\begin{theorem}\label{theo:truncationkp}
  Let $n,m\ge 1$, $1\le p<\infty$, $\Omega\subset\R^n$ bounded,
  Lipschitz, not empty. Then there is a constant $C$ such that for any $u\in
  W^{1,p}(\Omega;\R^m)$  and any $\lambda>0$ there is $v\in
  \Lip(\R^n;\R^m)$ such that:
  \begin{enumerate}
  \item $\|D v\|_\infty\le C \lambda$;
    \item $\displaystyle 
      \calLn(\{x\in\Omega: u(x)\ne v(x)\})\le \frac{C}{\lambda^p}
      \int_{\{x\in \Omega: |Du|(x)>\lambda\}} |Du|^p\,dx$;
    \item $\displaystyle
      \|Du-Dv\|_p^p\le  C
      \int_{\{x\in \Omega: |Du|(x)>\lambda\}} |Du|^p\,dx$.
  \end{enumerate}
  \end{theorem}

  \begin{proof}[Proof (for a cube)] Working componentwise, we can assume $m=1$. 
  We prove it only for $\Omega=\R^n$ or $\Omega=(0,1)^n$.
  The key properties of the set that we need are that
for all $r\in (0,2\diam\,\Omega)$ and all $x\in \Omega$ one has
  \begin{equation}\label{eqomegaBrBr}
   |\Omega\cap B_r(x)|\ge C |B_r(x)|
  \end{equation}
  and the uniform Poincar\'e's inequality 
  \begin{equation}
  \min_{a\in \R} \int_{\Omega\cap B_r(x)}
  |f-a| \, dx\le c r\int_{\Omega\cap B_r(x)}
  |\nabla f| \, dx
  \end{equation}
  for all $f\in W^{1,1}(\Omega\cap B_r(x))$. The first is a simple geometrical fact, the second can 
  be obtained using Poincar\'e's inequality for convex sets, $\diam(B_r\cap\Omega)\le 2r$, and~\eqref{eqomegaBrBr}. 

    We  observe that it suffices to construct $v$ such that (i) and (ii) for $p=1$ hold. Indeed, if (i) and (ii) for $p=1$ hold then one computes
    \begin{equation}
     \int_{\{|Du|(x)>\lambda\}} \frac{|Du|}{\lambda} \,dx\le \int_{\{|Du|(x)>\lambda\}}  \frac{|Du|^p}{\lambda^p}\,dx,
    \end{equation}
    which proves (ii) for $p$,
and, separating the part of $\{u\ne v\}$ where $|Du|>\lambda$ from the rest and using (i),
\begin{equation}
   \|Du-Dv\|_p^p=
  \int_{\{u\ne v\}} |Du-Dv|^p\,dx
  \le c\lambda^p|\{u\ne v\}| + c
  \int_{\{|Du|>\lambda\}} |Du|^p\,dx,
\end{equation}
which proves (iii) for $p$.

We now start the construction. 
We define the set of ``large'' gradients (in the sense of the maximal function) by
\begin{equation}
  L^\lambda:=\{x\in\Omega: \exists r\in (0,2\diam\,\Omega): \strokedint_{\Omega\cap B(x,r)} |Du| \,dx\ge 2\lambda\}\,.
\end{equation}
 By
  Vitali's    covering 
  theorem there is a countable disjoint  subfamily $B_i:=B_{r_i}(x_i)$ such that
  \begin{equation}\label{eqllambdab5r}
    L^\lambda \subset \bigcup_i B_{5r_i}(x_i)\,.
  \end{equation}
  In particular, for any such ball,
  \newcommand\Dush{g}
shortening $\Dush:=|Du|$,
  \begin{alignat}1
    2\lambda &\le \frac{1}{|\Omega\cap B_i|} \int_{\Omega\cap B_i} \Dush\,dx\\
 &\le \frac{1}{|\Omega\cap B_i|} \int_{\Omega\cap B_i \cap \{\Dush>\lambda\}} \Dush\,dx
    +
    \frac{1}{|\Omega\cap B_i|} \int_{\Omega\cap B_i \cap \{\Dush\le\lambda\}} \Dush \,dx
\nonumber \\
&    \le \frac{1}{|\Omega\cap B_i|} \int_{\Omega\cap B_i \cap
      \{\Dush>\lambda\}} \Dush\,dx + \lambda\,.
  \end{alignat}
  This implies
  \begin{equation}
 |\Omega\cap B_i| \le \frac{1}{\lambda} \int_{\Omega\cap B_i \cap
      \{\Dush>\lambda\}} \Dush\,dx \,.
  \end{equation}
Since the balls are disjoint 
and $ |B_i|\le c |\Omega\cap B_i|$ we obtain
  \begin{equation}
    \sum_i |B_i| \le \frac{c}{\lambda} \int_{\Omega \cap
      \{\Dush>\lambda\}} \Dush \,dx\,.
  \end{equation}
  Further, \eqref{eqllambdab5r} gives
  \begin{equation}
    |L^\lambda| \le     \sum_i |B(x_i,5r_i)|
\le 5^n\sum_i |B(x_i,r_i)|
  \end{equation}
and therefore
  \begin{equation}\label{eqestllambdaqw}
  |L^\lambda|\le     \frac{C}{\lambda}
      \int_{\Omega\cap \{\Dush>\lambda\}} \Dush\,dx\,,
\end{equation}
which will be estimate (ii).

We next show that $u$ is $C\lambda$-Lipschitz on $\Omega\setminus L^\lambda$.
For $x\in \Omega$ and $r\in (0,\diam\,\Omega)$
we let $(u)_{x,r}$ denote the average of $u$ over $B_r(x)\cap\Omega$. 

We claim that for $x,y\in \Omega\setminus L^\lambda$ and
$|x-y|\le r\le r'\le 2r$ one has
\begin{equation}\label{eqtruncpoinc}
 |(u)_{x,r}-(u)_{y,r'}|\le Cr\lambda.
\end{equation}
Indeed,
by Poincar\'e's inequality
\begin{equation}
\int_{\Omega\cap B_r(x)} |u-(u)_{x,r}|dx
\le
Cr \int_{\Omega\cap B_r(x)} |Du|dx
\le Cr\lambda |B_r|,
\end{equation}
and the same for $B_{r'}(y)$. Using this and $|\Omega\cap B_r(x)\cap B_{r'}(y)|\ge \frac1C r^n$
(this holds since $B_{r/2}((x+y)/2)\subset  B_r(x)\cap B_{r'}(y)$, and \eqref{eqomegaBrBr}),
\begin{equation}\begin{split}
 |(u)_{x,r}-(u)_{y,r'}|\le&
 \strokedint_{\Omega\cap B_r(x)\cap B_{r'}(y)} |u-(u)_{x,r}|
 +|u-(u)_{y,r'}|
 dx\\
 \le &
\frac{C}{r^n}
 \int_{\Omega\cap B_r(x)} |u-(u)_{x,r}|
dx+
 \frac{C}{r^n}
 \int_{\Omega\cap B_{r'}(y)} |u-(u)_{y,r'}|
 dx\\
 \le &C\, r \, \lambda ,
\end{split}\end{equation}
which proves \eqref{eqtruncpoinc}.

Using \eqref{eqtruncpoinc} for $x=y$ and $r_i:=r2^{-i}$,
$\sum_{i\in\N} |(u)_{x,r_i}-
(u)_{x,r_{i+1}}|\le C\lambda r$,
and since for almost every $x$ one has $(u)_{x,r_i}\to u(x)$ as $i\to \infty$ we conclude
\begin{equation}
 |u(x)-(u)_{x,r}|\le c\lambda r
\end{equation}
for almost every $x\in \Omega\setminus L^\lambda$.
Combining this and
\eqref{eqtruncpoinc} for $r=r'=|x-y|$, and enlarging $L^\lambda$ by a null set, leads to the desired inequality
\begin{equation}
 |u(x)-u(y)|\le C\lambda |x-y|
\end{equation}
on $\Omega\setminus L^\lambda$.

Finally, $v$ is constructed via Kirszbraun's theorem as a $C\lambda$-Lipschitz extension of the restriction of $u$ to $\Omega\setminus L^\lambda$.
\end{proof}

\section{Counterexample to rigidity in $L^1$ and $L^\infty$}\label{sec:counterex}

We show that Korn's inequality does not hold for $p=1$. This implies, by a straightforward linearization argument, that the nonlinear estimate also does not hold for $p=1$. The linear result also implies that the space of functions of bounded deformation ($BD(\Omega)$) is strictly larger than the space of functions of bounded variation ($BV(\Omega;\R^n)$).

We start with a warm-up.
\begin{lemma}\label{lemmacounterexampleOn}
 There is $u\in\Lip((-1,1)^n;\R^n)$ such that $Du\in \OS(n)$ almost everywhere, but $u$ is not affine. In particular, both Liouville and the quantitative rigidity  estimate do not hold if $\OS(n)$ is used in place of $\SO(n)$.
\end{lemma}
\begin{proof}
 We set $\displaystyle
 u(x):=(|x_1|, x_2, \dots, x_n)$. Then $Du=\diag(\pm1,1,\dots 1)\in \OS(n)$, but $u$ is not affine.
\end{proof}

Assume that $u:\R^n\to\R^m$ is a piecewise affine map, with $Du\in\{A,B\}$, for some $A,B\in\R^{m\times n}$. Let $\Gamma$ be the boundary between the regions $\{Du=A\}$ and $\{Du=B\}$. 
As $u$ is continuous and piecewise affine, $\Gamma$ is contained in a union of hyperplanes. Let $x\in \Gamma$, and let $t$ be a tangent vector to $\Gamma$ in $x$. Then 
$\partial_t u(x)$ has the same value on both sides of $\Gamma$, therefore $At=Bt$. This means that $A-B$ has rank at most one, and in particular $A-B=a\otimes b$ with $b$ a vector normal to $\Gamma$.

We show that if $A-B$ is rank one then a construction is indeed possible, and if a small error is permitted one can make the construction affine on the boundary.

\begin{lemma}\label{lemmaconstrlaminate}
Let $A,B\in\R^{m\times n}$ with $\rank(A-B)=1$, $\Omega\subset\R^n$ a bounded polygonal set, $\lambda\in[0,1]$, $u_*(x):=(\lambda A + (1-\lambda) B)x$. Then there
  is a sequence  of continuous piecewise affine maps $v_j:\Omega\to\R^m$ 
  such that 
  $v_j(x)=u_*(x)$ for all $x\in\partial\Omega$, $|Dv_j|\le |A|+|B|+1$ almost
  everywhere, 
  \begin{equation}
    |\{Dv_j=A\}|\to \lambda|\Omega| \text{ and }   |\{Dv_j=B\}|\to (1-\lambda)|\Omega|,
  \end{equation}
and $v_j\to u_*$ uniformly.
\end{lemma}
By piecewise affine we mean that $\Omega$ can be subdivided into finitely many polygons such that $v_j$ is affine on each of them; the decomposition depends on $j$.  A polygonal set is a set whose boundary is contained in a finite union of hyperplanes.
\begin{proof}
We can assume $\Omega$ convex (otherwise we decompose it into finitely many simplices, using 
$u_*$ as boundary datum also on all new boundaries).
We choose $a\in\R^m$, $b\in\R^n$, such that $A-B=a\otimes b$ and  $|a|= 1$. Let $h:\R\to\R$ be a 1-periodic Lipschitz function with
  $h(0)=0$, $h'(t)=1-\lambda$ for $t\in (0,\lambda)$, $h'(t)=-\lambda$
  for $t\in (\lambda,1)$. Set
  \begin{equation}
    v_j(x):=u_*(x) + a \min \{ \frac1j h(jx\cdot b), \dist(x, \partial\Omega)\}\,,
  \end{equation}
  so that
  \begin{equation}
   Dv_j(x)\in\{Du_*+
   h'(jx\cdot b)a\otimes b,
   Du_* + a \otimes n_{\pi x}\}
  \end{equation}
almost everywhere, with $n_{\pi x}$ being the inner normal to $\partial\Omega$ in the projection $\pi x$ of $x$.

  It is easy to check that all properties are satisfied. In particular, on the set where $h'=1-\lambda$
  and $h(\dots)<j\dist(\dots)$
  one has $Dv_j=Du_*+(1-\lambda) (A-B)=A$, and correspondingly where $h'=-\lambda$.
  We remark that the minimum of two Lipschitz functions is Lipschitz, with a constant which is the largest of the two, that $x\mapsto \dist(x,\partial\Omega)$ is 1-Lipschitz, and that its gradient is the (inner) normal to $\partial\Omega$ on the projection of $x$.
\end{proof}

We next discuss laminates, which were
introduced by Pedregal \cite{Pedregal93}
as an efficient way of tracking iterated constructions of this type. They are a special
case of Young measures generated by sequences of gradients \cite{KinderlehrerPedregal91}, see also
\cite{Mueller99LN,Kirchheim03,Rindler18}.

Given $u:\Omega\subset\R^n\to\R^m$, $W^{1,1}$, we define the
distribution of $Du$ as the
probability measure
$\mu_u\in\calP(\R^{m\times n})$ given by
\begin{equation}
 \mu_u:= \frac1{|\Omega|} (Du)_\# \calL^n
 =\frac1{|\Omega|} 
 \calL^n \circ (Du)^{-1},
\end{equation}
which means that for a Borel set $E\subset\R^{m\times n}$ one has
\begin{equation}
 \mu_u(E):=\frac{|\{x\in\Omega: Du(x)\in E\}|}{|\Omega|}.
\end{equation}

Example: If $u(x)=\xi x$, then $\mu_u=\delta_\xi$.

Let us now consider a sequence $v_j$ as obtained from Lemma~\ref{lemmaconstrlaminate}. For each of them, the corresponding measure takes the form
\begin{equation}
 \mu_{v_j}=c_A^j \delta_A+c_B^j\delta_B + \sum_i c_i^j \delta_{\xi_i}
\end{equation}
where the sum is finite, $c_A^j\to\lambda$, $c_B^j\to1-\lambda$, and by normalization necessarily $\sum_ic_i^j\to0$. Shortly,
\begin{equation}
 \mu_{v_j}\to\lambda \delta_A+(1-\lambda)\delta_B.
\end{equation}
By this we mean strong convergence of measures: 
\begin{equation}
 |\mu_{v_j}-[\lambda \delta_A+(1-\lambda)\delta_B]|
 =|c^j_A-\lambda|+|c^j_B-(1-\lambda)| + \sum_i c_i^j\to0.
\end{equation}

The action of the Lemma can be represented by the ``splitting'' operator:
\newcommand{\curly}{\mathrel{\leadsto}}
\begin{equation}
 \delta_{\lambda A+(1-\lambda) B}
 \curly 
 \lambda \delta_A + (1-\lambda) \delta_B.
\end{equation}
Iterating the Lemma, we see that we can approximate any measure that is obtained from $\delta_F$ by a finite sequence of splittings. A probability measure $\mu'$ is obtained from $\mu$ by splitting,
$\mu\curly \mu'$, if
there are matrices $A$ and $B$
with $\rank(A-B)\le1$, $\lambda\in(0,1)$, and $s\ge0$ such that
\begin{equation}
 \mu'=\mu-s\delta_{\lambda A+(1-\lambda)B} 
 + s\lambda \delta_A + s(1-\lambda) \delta_B.
\end{equation}
Since all measures have to be positive, this implies that $\mu\ge s\delta_{\lambda A+(1-\lambda)B}$. 

\begin{figure}
 \centering\includegraphics[height=8cm]{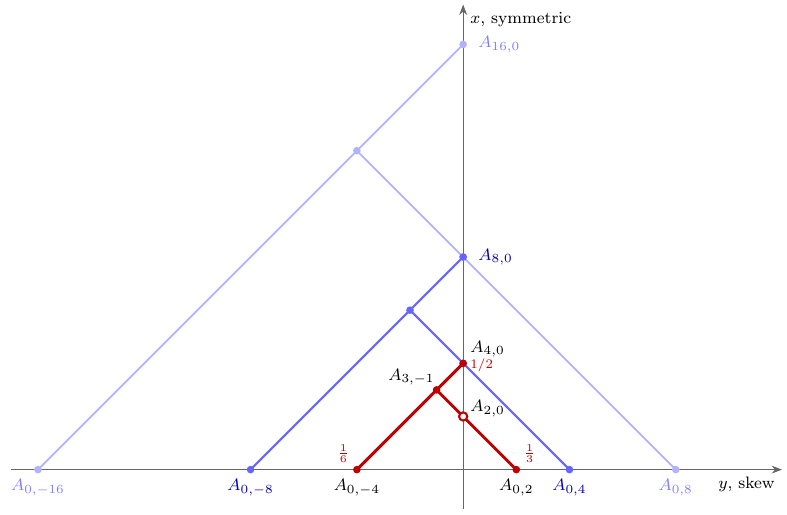}
 \caption{Sketch of the laminate used in the proof of Theorem~\ref{theostaircasekorn}.\label{figurestaircase}}
\end{figure}

The next theorem is a variant of a well-known result by Ornstein (1962),  \cite{Ornstein62}. We follow the proof given in \cite{ContiFaracoMaggi2005}, see also \cite{KirchheimKristensen2016}
for generalizations.

\begin{theorem}\label{theostaircasekorn}
 Let $\Omega:=(0,1)^n$. For every $k>0$ there is a Lipschitz map $u_k:\Omega\to\R^n$ such that
 \begin{equation}
  \min_{A}\int_\Omega |Du_k-A|
dx\ge k \int_\Omega |Du_k+Du_k^T|dx>0.
 \end{equation}
\end{theorem}
(the last inequality ensures that the assertion is nontrivial, eliminating cases where the right-hand side is zero.)
\begin{proof}
We perform the construction in the space of matrices, fix the corresponding measures, and in the end  pass to continous,  piecewise affine
functions using Lemma~\ref{lemmaconstrlaminate}. We work in $n=2$ for notational simplicity, the extension to higher dimension is immediate.

We focus on a two-dimensional subspace of $\R^{2\times 2}$ parametrized by
\begin{equation}
 A_{x,y}:=\begin{pmatrix} 0 &x+y  \\ x-y& 0 \end{pmatrix}.
\end{equation}
We observe that $A_{0,y}$ is skew-symmetric, 
 and that $A_{t,t}$ and $A_{t,-t}$ are rank-one. 
Using the first rank-one matrix, we see that for any $x,y,t\in\R, \lambda\in[0,1]$ we have the splittings
\begin{equation}\label{eqsplittype1}
 \delta_{A_{x,y}}
 \curly
 \lambda
 \delta_{A_{x+(1-\lambda)t,y+(1-\lambda)t}}
+(1- \lambda)
 \delta_{A_{x-\lambda t,y-\lambda t}}
\end{equation}
and with the second one, analogously
\begin{equation}
\label{eqsplittype2}
\delta_{A_{x,y}}
 \curly
 \lambda
 \delta_{A_{x+(1-\lambda)t,y-(1-\lambda)t}}
+(1- \lambda)
 \delta_{A_{x-\lambda t,y+\lambda t}},
\end{equation}
a sketch is given in Figure~\ref{figurestaircase}.
For brevity in the following we write $\delta_{x,y}$ for $\delta_{A_{x,y}}$. 

We start with the matrix $A_{2,0}$, and consider the splitting
\begin{equation}
 \delta_{2,0}\curly\frac13 \delta_{0,2}+\frac23 
 \delta_{3,-1}
\end{equation}
(one can check that this is 
\eqref{eqsplittype2}
with 
$x=2$, $y=0$, $\lambda=\frac13$,
$t=-3$). The last matrix can be split again, 
\begin{equation}
 \delta_{3,-1}\curly\frac14 \delta_{0,-4}+\frac34 
 \delta_{4,0}
\end{equation}
(one can check that this is 
\eqref{eqsplittype1}
with 
$x=3$, $y=-1$, $\lambda=\frac14$,
$t=-4$).
Combining the two,
\begin{equation}
\nu^0:= \delta_{2,0}\curly \nu^1:=\frac13 \delta_{0,2}+\frac23 \left[
 \frac14 \delta_{0,-4}+\frac34
 \delta_{4,0}\right]
 =\frac13 \delta_{0,2}+
 \frac16 \delta_{0,-4}+\frac12
 \delta_{4,0}.
\end{equation}
The final matrix ($A_{4,0}$) is twice the one we started with ($A_{2,0}$), hence we can iterate the procedure. At step $j$ we split
\begin{equation}
 \delta_{2^j,0}\curly\frac13 \delta_{0,2^j}+
 \frac16 \delta_{0,-2^{j+1}}+\frac12 
 \delta_{2^{j+1},0},
\end{equation}
observing that $\delta_{2^j,0}$  appears with weight $2^{1-j}$ at the previous step. By induction,  after $J$ steps we obtain 
\begin{equation}\label{eqdefnuJ}
\nu^0\curly \nu^J:=\frac1{2^{J}}\delta_{2^{J+1},0}
 + \sum_{j=1}^J \left[\frac1{3\cdot 2^{j-1}} \delta_{0,2^j}
 +\frac{1}{3\cdot2^{j}}
 \delta_{0,-2^{j+1}}\right].
\end{equation}
At this point we compute the averages. Since $|A_{x,y}+A_{x,y}^T|=2|A_{x,0}|=
2\sqrt2 |x|$,
for the symmetric part only the first term in \eqref{eqdefnuJ} is relevant, and
\begin{equation}\label{eqfft2}
 \int_{\R^{2\times 2}}
 |F+F^T| d\nu^J(F)=  2\sqrt2
 \frac{2^{J+1}}{2^J}=4\sqrt2.
\end{equation}
Further,
since $(A_{x,y})_{12}
- (A_{x,y})_{21}
=2y$,
from the second term in \eqref{eqdefnuJ} we get
\begin{equation}
 \int_{\R^{2\times 2}}
 (F_{12}-F_{21})_+ d\nu^J (F) =  
 2\sum_{j=1}^J
 \frac{2^j}{3\cdot 2^{j-1}} = \frac43 J,
\end{equation}
and similarly from the third one
\begin{equation}
 \int_{\R^{2\times 2}}
 (F_{12}-F_{21})_- d\nu^J (F) =  
 2\sum_{j=1}^J
 \frac{2^{j+1}}{3\cdot 2^{j}} = \frac43 J.
\end{equation}
Let $A\in \R^{2\times 2}$, assume $A_{12}\le A_{21}$ (the other case is analogous).
Then 
\begin{equation}
|F-A|\ge\frac1{\sqrt2}|(F_{12}-F_{21})-(A_{12}-A_{21})|
\ge \frac1{\sqrt2}(F_{12}-F_{21})_+.
\end{equation}
Therefore,
recalling~\eqref{eqfft2},
\begin{equation}
 \min_{A} \int_{\R^{2\times 2}}
 |F-A| d\nu^J(F) \ge
 \frac{2\sqrt2}3 J\ge
\frac16 J
 \int_{\R^{2\times 2}} |F+F^T| d\nu^J(F).
\end{equation}
We first choose $J$ such that $\frac16J\ge k+1$, and then a sequence $u^i$ which approximates $\nu^J$
by using $2J$ times
Lemma~\ref{lemmaconstrlaminate}. For $i$ large
enough,
\begin{equation}
 \min_A \int_{\Omega}
 |Du^i-A| dx  \ge (\frac16J-1)
 \int_\Omega |Du^i+(Du^i)^T|dx
\end{equation}
which concludes the proof.
\end{proof}

We finally recall the counterexample to the $p=\infty$ case.
\begin{lemma}\label{lemmaconstrlinfty}
  For any $n\ge 2$ there is a sequence of bilipschitz functions
  $v_k:\R^n\to\R^n$ such that
  \begin{equation*}
\min_{F\in\R^{n\times n}}    \|D v_k-F\|_{L^\infty(B_1)}\ge  k
  \|     \dist(Dv_k, \SO(n))\|_{L^\infty(\R^n)}>0.
  \end{equation*}
\end{lemma}
\begin{proof}
  We work for $n=2$, the construction can be extended to $\R^n$ using
  the identical map on the other components.
  We use polar coordinates,
  $x=\rho e_\theta$.
The map is a logarithmic spiral, defined by
  \begin{equation*}
    v_k(x) :=  \vectdue{\rho\cos(\theta+(\ln \rho)/k)}
{\rho \sin(\theta+(\ln
    \rho)/k)} = \rho e_{\psi}, \hskip1cm \psi := \theta+\frac1k\ln \rho.
  \end{equation*}
  It is smooth away from the origin, and bijective. We compute
\begin{equation*}
    \frac{\partial v_k}{\partial \rho} = e_{\psi} +
    \frac1k e^\perp_{\psi} \,, \hskip1cm
    \frac{1}{\rho}\frac{\partial v_k}{\partial \theta} = e^\perp_{\psi}\,,
  \end{equation*}
  Therefore the distance of $Dv_k$ from the rotation that maps $e_\theta$ to $e_\psi$ is $1/k$, and $\dist(Dv_k,  \SO(2))\le 1/k$.
  On the other hand, in the points $z_j=(e^{-jk\pi},0)$,  $j\in\N$, we have $\theta=0$, $\psi=-j\pi$, and therefore
  \begin{equation*}
    \frac{\partial v_k}{\partial x_1}(z_j)=
    \frac{\partial v_k}{\partial \rho}= e_{\psi} +
\frac1k e^\perp_{\psi}= (-1)^j\vectdue{1}{1/k}.
  \end{equation*}
  Since $Dv_k$ is continuous away from the origin, for any matrix $F$ by a triangular inequality we obtain
  $\|Dv_k-F\|_{L^\infty}\ge \frac12|Dv_k(z_2)-Dv_k(z_3)|\ge 1$.
\end{proof}
The same holds for Korn's inequality. One essentially uses a linearization of the above construction, after truncation around the singularity.
\begin{lemma}\label{lemmaconstrlinftyKorn}
  For any $n\ge 2$ there is a sequence of Lipschitz functions
  $v_k:\R^n\to\R^n$ such that
  \begin{equation*}
  \min_{F\in\R^{n\times n}}    \|D v_k-F\|_{L^\infty(B_1)} \ge k 
  \|     Dv_k+Dv_k^T\|_{L^\infty(\R^n)}>0.
  \end{equation*}
\end{lemma}
\begin{proof}
  We work for $n=2$, the construction can be trivially extended to $\R^n$.
For a sequence $M_k\to\infty$ fixed below, 
define $v_k:\R^2\to\R^2$ by
 \begin{equation}
v_k(x):=(M_k\wedge \log\frac1{|x|})_+ Jx ,
\hskip5mm 
J:=\begin{pmatrix}0&-1\\ 1&0\end{pmatrix}.
\end{equation}
and compute, writing $x^\perp:=Jx$,
\begin{equation}
Dv_k=(M_k\wedge \log\frac1{|x|})_+ \,J-\frac{x^\perp\otimes x}{|x|^{2}} \chi_{B_1\setminus B_{e^{-M_k}}},
\end{equation}
in particular, each $v_k$ is Lipschitz.
The first term is skew-symmetric, and the second one uniformly bounded. In particular, 
$|Ev_k|\le 1$ pointwise.
At the same time, $Dv_k$ is continuous on 
the sets $0<\log\frac1{|x|}< M_k$ and $\log\frac1{|x|}>M_k$, with
\begin{equation}
 (Dv_k)_{21}(t,0)=\begin{cases} 
 M_k,& \text{ for } |t|< e^{-M_k},\\
\log\frac 1{|t|}-1,& \text{ for }  e^{-M_k}<|t|<1.
                  \end{cases}
\end{equation}
For any matrix $F$  by a triangular inequality we obtain
  $\|Dv_k-F\|_{L^\infty}\ge \frac{M_k+1}2\ge M_k/2$. It suffices to pick $M_k=4k$.
\end{proof}

\appendix
\section{Uniformly Lipschitz domains}\label{app:uniform}
We show that certain estimates on Sobolev functions hold uniformly for a class of {bounded open} sets which are uniformly Lipschitz. We focus on bounded sets and use the
definition from~\cite{ContiZwicknagl}, which is a variant of the one in \cite[Def.~13.11]{leoni:2017}.
For $x\in\R^n$, we use the notation $x=(x',x_n)$ with $x'\in\R^{n-1}$ and $x_n\in\R$.
\begin{definition}\label{def:lipschitz}
Let $L$, $R>0$. An open set $\Omega\subseteq\R^n$ is $(L,R)$-Lipschitz if there is $\eps>0$ such that:
 \begin{enumerate}
  \item\label{def:lipschitzdiam}  $|x-y|< R\eps$ for all $x,y\in\Omega$;
  \item\label{def:lipschitzLip} For each $x\in\partial\Omega$ there are $f_x\in\Lip(\R^{n-1};\R)$ with $\Lip(f_x)\le L$
and an isometry $I_x:\R^n\to\R^n$
  such that $B_\eps(x)\cap\Omega=B_\eps(x)\cap V_x$, where
  \begin{equation}\label{eqdeflipck}
   V_x:=I_x\{ (y',y_n)\in\R^{n-1}\times \R: y_n<f_x(y')\}.
  \end{equation}
 \end{enumerate}
\end{definition}
By compactness of $\partial\Omega$ one immediately shows that for any bounded Lipschitz set there are $L$ and $R$ such that $\Omega$ is $(L,R)$-Lipschitz.
Minor changes in the proof of the weighted-Poincar\'e inequality (see~\cite{ContiZwicknagl}) permit to show
that the constant in Theorem~\ref{theoweightpoincare}  depends on the domain $\Omega$ only through $n$, $L$ and $R$.
This implies directly that the constant in Lemma~\ref{lemmamollify}
depends on $\Omega$ only via $n$, $L$ and $R$, and therefore that
the same holds for both Korn's inequality and the Friesecke-James-M\"uller rigidity statements.
\begin{theorem}\label{theoextunifLip}
Let $\Omega\subset\R^n$ be open, bounded, connected, $(L,R)$-Lipschitz for some $L$, $R>0$.
Then in Theorems~\ref{T:Korn-Version2}, \ref{theoweightpoincare} and \ref{satzFJM2002} the constant can be chosen as a function of $n$, $p$, $L$ and $R$.
\end{theorem}
\begin{proof}
 The proof is given in~\cite{ContiZwicknagl} (Theorems~5.5 and 5.10) and not presented here.
\end{proof}

\section*{Acknowledgements}
I thank the participants of the classes in Bonn, Roma and Torino for many interesting comments on the lectures and on preliminary versions of these lecture notes.
Special thanks go to
Riccardo Adami, Malte Borken, Maicol Caponi, Federico Luigi Dipasquale, Simone Dovetta, Adriana Garroni and Barbara Zwicknagl for their comments and suggestions.
I gratefully acknowledge hospitality and funding from Sapienza, Universit\`a di Roma, and Politecnico di Torino, where these notes were partially developed.
This work was partially supported
by the Deutsche Forschungsgemeinschaft (DFG) through projects
CRC~1060 -- 211504053 and
CRC~1720 -- 539309657.

\addcontentsline{toc}{section}{References}
\printbibliography

\end{document}